\documentclass[11pt]{amsart}
\usepackage{times}
\usepackage{comment}
\usepackage{amssymb}
\usepackage{color}
\usepackage{tikz}

\reversemarginpar
\def\1#1{\overline{#1}}
\def\2#1{\widetilde{#1}}
\def\3#1{\widehat{#1}}
\def\4#1{\mathbb{#1}}
\def\5#1{\frak{#1}}
\def\6#1{{\mathcal{#1}}}

\newcommand{\de}{\partial}
\newcommand{\R}{\mathbb R}

\newcommand{\C}{\mathbb C}
\newcommand{\D}{\mathbb D}
\newcommand{\oD}{\overline{\mathbb D}}
\newcommand{\N}{\mathbb N}

\newcommand{\Ma}{\mathcal M}

\renewcommand{\epsilon}{\varepsilon}
\renewcommand{\kappa}{\varkappa}

\def\Re{{\sf Re}\,}
\def\Im{{\sf Im}\,}

\def\id{{\sf id}}

\newtheorem{theorem}{Theorem}[section]
\newtheorem{lemma}[theorem]{Lemma}
\newtheorem{proposition}[theorem]{Proposition}
\newtheorem{corollary}[theorem]{Corollary}

\theoremstyle{definition}
\newtheorem{definition}[theorem]{Definition}
\newtheorem{example}[theorem]{Example}

\theoremstyle{remark}
\newtheorem{remark}[theorem]{Remark}
\numberwithin{equation}{section}

\begin{document}

\title[Discontinuities and measures of semigroups]{Discontinuities and measures of semigroups of holomorphic self-maps of the unit disc}

\author[F. Bracci]{Filippo Bracci}
\address{F. Bracci: Dipartimento di Matematica e Informatica ``U. Dini''\\ Universit\`a di Firenze\\ Viale Morgagni 67/A\\ 50134 Firenze, Italy}
\email{filippo.bracci@unifi.it}
\author[M. D. Contreras]{Manuel D. Contreras}
\author[S. D\'iaz-Madrigal]{Santiago D\'iaz-Madrigal}
\address{M. D. Contreras, S. D\'iaz-Madrigal: Camino de los Descubrimientos, s/n, Departamento
de Matematica Aplicada II and IMUS, Universidad de Sevilla, Sevilla, 41092, Spain}
\email{contreras@us.es}
\email{madrigal@us.es}

\thanks{The first author is partially supported by GNSAGA of INdAM. The research of the second and the third authors  was supported in part by Ministerio de Ciencia e Innovaci\'on, Spain, project PID2025-167700NB-I00. These authors thank IMUS-Mar\'ia de Maeztu grant CEX2024-001517-M - Apoyo a Unidades de Excelencia Mar\'ia de Maeztu for supporting this research, funded by MICIU/AEI/10.13039/501100011033.}


\begin{abstract}
We study the boundary behavior of a continuous semigroup $(\varphi_t)$ of holomorphic self-maps of the unit disc $\D$ by means of two finite positive Borel measures on $\de\D$: the Herglotz measure $\mu$ of the Berkson-Porta function $p$ of the semigroup, and the Herglotz measure $\mu^\ast$ of $1/p$. Our starting point is the inner-outer decomposition of the iterates, which gives a measure-theoretic proof of the Aharonov-Elin-Reich-Shoikhet formula and shows that the measures $-\frac1t\log|\varphi_t^\ast|\,dm$ converge weak-$\ast$ to $|\zeta-\tau|^2\mu$ as $t\to0^+$, where $\tau$ is the Denjoy-Wolff point of the semigroup.

We show that $\mu$ and $\mu^\ast$ detect  boundary regular fixed points, contact arcs and the type of the semigroup, and that the boundary fixed points and the discontinuities of the semigroup are, respectively, the points where the logarithmic potential of $\mu^\ast$ is infinite and the points where it has no limit. As a consequence, we prove that a subset of $\de\D$ is the set of boundary fixed points of a semigroup if and only if it is a $G_\delta$ set of logarithmic capacity zero, while the set of discontinuities of a semigroup can have full Lebesgue measure.
\end{abstract}

\date{\today}

\maketitle
\tableofcontents

\section{Introduction}\label{sec:intro}

Let $\D\subset\C$ be the unit disc. A {\sl continuous semigroup} $(\varphi_t)$ of holomorphic self-maps of $\D$ is a continuous morphism of semigroups $t\mapsto \varphi_t$ from $([0,+\infty),+)$, endowed with the Euclidean topology, to $({\sf Hol}(\D,\D),\circ)$, endowed with the topology of uniform convergence on compacta. That is, $\varphi_0={\sf id}_\D$, $\varphi_{t+s}=\varphi_t\circ\varphi_s$ for all $t,s\geq0$, and $\varphi_t\to{\sf id}_\D$ uniformly on compacta as $t\to0^+$. Semigroups in $\D$ have been studied for a long time, since they appear naturally in many different contexts, such as fractional iteration and embedding problems in holomorphic dynamics, Loewner theory, semigroups of composition operators on spaces of holomorphic functions---which was the original motivation of Berkson and Porta \cite{Ber-Por}---and continuous-time branching processes. We refer the reader to the monograph \cite{BCDbook} and references therein for a comprehensive account of the theory.

A semigroup is determined by its {\sl infinitesimal generator}, that is, the holomorphic function $G:\D\to\C$ such that $\frac{\de\varphi_t(z)}{\de t}=G(\varphi_t(z))$ for all $z\in\D$ and $t\geq0$. 
If $(\varphi_t)$ is not the trivial group $\varphi_t\equiv\mathrm{id}_{\mathbb{D}}$, there exists a unique point $\tau\in\overline{\mathbb{D}}$, the \emph{Denjoy-Wolff point} of $(\varphi_t)$, which is the attracting point of the semigroup unless $(\varphi_t)$ is an elliptic group: if $(\varphi_t)$ is not an elliptic group, then $\varphi_t\to\tau$ uniformly on compacta of $\mathbb{D}$ as $t\to+\infty$, while, if $(\varphi_t)$ is an elliptic group, that is, a group of automorphisms of $\mathbb{D}$ with a common fixed point in $\mathbb{D}$, then $\tau$ is this fixed point (see \cite[Section~8.3]{BCDbook}).
The semigroup is {\sl elliptic} if $\tau\in\D$ and {\sl non-elliptic} if $\tau\in\de\D$. By the celebrated Berkson-Porta formula \cite{Ber-Por}, there exists a holomorphic function $p:\D\to\C$ with $\Re p\geq0$, the {\sl Berkson-Porta function} of $(\varphi_t)$, such that
\[
G(z)=(\overline\tau z-1)(z-\tau)\,p(z),\qquad z\in\D,
\]
and, conversely, every non-zero function of this form generates a semigroup with Denjoy-Wolff point $\tau$.

The starting point of this paper was the study of the inner-outer decomposition of the iterates of a semigroup. Since every $\varphi_t$ is univalent, its inner factor is either a unimodular constant or a single Blaschke factor (see Lemma~\ref{lem:univalent}). Hence, the boundary behavior of $\varphi_t$ is encoded in its outer factor, that is, in $\log|\varphi_t^\ast|$, where $\varphi_t^\ast$ denotes the non-tangential boundary values of $\varphi_t$. Differentiating the inner-outer decomposition of $\varphi_t$ at $t=0$, we obtain a measure-theoretic proof of the Aharonov-Elin-Reich-Shoikhet formula \cite{AERS} for infinitesimal generators (see Theorem~\ref{thm:measure} and Corollary~\ref{cor:AERS}), and, more importantly for our aims, we prove (see Corollary~\ref{cor:measure-limit}) that
\begin{equation}\label{Eq:intro-limit}
-\frac1t\log|\varphi_t^\ast|\,dm\ \longrightarrow\ |\zeta-\tau|^2\mu\qquad\hbox{weak-$\ast$, as $t\to0^+$},
\end{equation}
where $m$ is the normalized Lebesgue measure on $\de\D$ and $\mu$ is the {\sl measure} of the semigroup. Namely, $\mu$ is the Herglotz measure of $p$, that is, the unique finite positive Borel measure on $\de\D$ such that
\[
p(z)=i\,\Im p(0)+\int_{\de\D}\frac{\zeta+z}{\zeta-z}\,d\mu(\zeta),\qquad z\in\D.
\]
Roughly speaking, \eqref{Eq:intro-limit} says that $\mu$ measures the infinitesimal rate at which the semigroup pushes the points of $\de\D$ inside $\D$. Since $p$ has no zeros in $\D$ (unless $(\varphi_t)$ is the trivial group), we can also consider the {\sl dual measure} $\mu^\ast$ of $(\varphi_t)$, that is, the Herglotz measure of $1/p$:
\[
\frac{1}{p(z)}=i\,\Im \frac{1}{p(0)}+\int_{\de\D}\frac{\zeta+z}{\zeta-z}\,d\mu^\ast(\zeta),\qquad z\in\D.
\]
Formula \eqref{Eq:intro-limit} suggests that the measures $\mu$ and $\mu^\ast$ should describe the boundary behavior of the semigroup, namely, boundary fixed points, contact arcs and  discontinuities. This turns out to be the case. For instance, a point $\sigma\in\de\D\setminus\{\tau\}$ is a  boundary regular fixed point of $(\varphi_t)$ if and only if $\mu^\ast(\{\sigma\})>0$, and in this case $\mu^\ast(\{\sigma\})=\frac{|\sigma-\tau|^2}{2\ell_\sigma}$, where $\varphi_t'(\sigma)=e^{\ell_\sigma t}$ (see Proposition~\ref{prop:BRFP}). Every contact arc of $(\varphi_t)$ is $\mu$-null and, conversely, $\mu$-null open arcs which do not contain boundary fixed points are contact arcs (see Proposition~\ref{prop:contact-arc-measure}). Moreover, a point $\sigma\in\de\D\setminus\{\tau\}$ is the final point of two maximal contact arcs if and only if $\mu(\{\sigma\})>0$ and $\sigma$ is an isolated point of the support of $\mu$ (see Corollary~\ref{cor:two-arcs}).

The type of a non-elliptic semigroup can also be read from its measures. If $\tau\in\de\D$ and $\lambda\geq 0$ is the spectral value of $(\varphi_t)$, that is, $\angle\lim_{z\to\tau}\varphi_t'(z)=e^{-\lambda t}$, then $\lambda=2\mu(\{\tau\})$. The distinction between hyperbolic semigroups and parabolic semigroups of positive or zero hyperbolic step is subtler, and it is given in terms of the atom $\mu^\ast(\{\tau\})$, of the {\sl height measure}
\[
\eta:=\frac{2\pi}{|\zeta-\tau|^2}\,\mu^\ast\quad \hbox{on $\de\D\setminus\{\tau\}$},
\]
of the two half-circles of $\de\D$ with end points $\tau$ and $-\tau$, and of the number
\[
\beta=\int_{\partial\mathbb{D}\setminus\{\tau\}} i\,\frac{\zeta+\tau}{\zeta-\tau}\,d\mu^*(\zeta)-\operatorname{Im}\frac{1}{p(0)}\in[-\infty,+\infty],
\]
which is defined whenever the positive or the negative part of the (real-valued) integrand is $\mu^*$-integrable (see Definition~4.1 and Theorem~4.5 for the precise statement).
 For instance, $(\varphi_t)$ is hyperbolic if and only if $\mu^\ast(\{\tau\})=0$, $\eta(\de\D\setminus\{\tau\})<+\infty$ and $\beta=0$, and, in this case, $\lambda\,\eta(\de\D\setminus\{\tau\})=\pi$. The name ``height measure'' comes from the fact that, if $h$ is the Koenigs function of $(\varphi_t)$, normalized so that $h\circ\varphi_t=h+t$, then the radial limit of $\Im h$ is a non-increasing function on $\de\D\setminus\{\tau\}$ whose jumps are given by $\eta$ (see Theorem~\ref{thm:heights}).

Let us now turn to discontinuities. Let $(\varphi_t)$ be a semigroup in $\D$, not the trivial group, with Denjoy-Wolff point $\tau\in\oD$ and Koenigs function $h$ (see Section~\ref{sec:fixed} for the definition in the elliptic case). It is known (see \cite[Section~11.3]{BCDbook}) that, for $\sigma\in\de\D\setminus\{\tau\}$, $\varphi_t$ extends continuously at $\sigma$ for every $t>0$ if and only if it does for some $t>0$, if and only if $h$ has an unrestricted limit at $\sigma$ in $\C\cup\{\infty\}$. A point $\sigma\in\de\D\setminus\{\tau\}$ at which this does not happen is a {\sl discontinuity} of $(\varphi_t)$, and it is an {\sl unbounded discontinuity} if, in addition, $\infty$ belongs to the cluster set of $h$ at $\sigma$. We denote by $S(h)$ the set of discontinuities and by $S_u(h)$ the set of unbounded discontinuities of $(\varphi_t)$. In particular, all the iterates $\varphi_t$ belong to the disc algebra if and only if one of them does, if and only if $S(h)=\emptyset$. Discontinuities played a major role in the recent paper \cite{BGY}, where they appear in the study of complete frequencies for Koenigs domains.

In order to describe discontinuities in terms of measures, we need the {\sl logarithmic potential} of a finite positive Borel measure $\nu$ on $\de\D$, that is,
\[
U_\nu(z):=\int_{\de\D}\log\frac{1}{|\zeta-z|}\,d\nu(\zeta)\in(-\infty,+\infty],\qquad z\in\oD.
\]
The function $U_\nu$ is lower semicontinuous on $\oD$ and $\lim_{r\to1^-}U_\nu(r\sigma)=U_\nu(\sigma)$ for every $\sigma\in\de\D$ (see Lemma~\ref{lem:potential}). With this definition at hand, we can state our main result (see Theorem~\ref{thm:potential}):

\begin{theorem}\label{Thm:main-intro}
Let $(\varphi_t)$ be a semigroup in $\D$, not the trivial group, with Denjoy-Wolff point $\tau\in\oD$, Koenigs function $h$ and dual measure $\mu^\ast$, and let $\sigma\in\de\D\setminus\{\tau\}$. Then $h$ has an unrestricted limit at $\sigma$ in $\C\cup\{\infty\}$ if and only if $U_{\mu^\ast}$ has an unrestricted limit at $\sigma$ in $(-\infty,+\infty]$. Moreover,
\begin{enumerate}
\item $\sigma$ is a boundary fixed point of $(\varphi_t)$ if and only if $U_{\mu^\ast}(\sigma)=+\infty$;
\item $\sigma$ is a discontinuity of $(\varphi_t)$ if and only if
\[
U_{\mu^\ast}(\sigma)<\limsup_{\D\ni z\to\sigma}U_{\mu^\ast}(z);
\]
\item $\sigma$ is an unbounded discontinuity of $(\varphi_t)$ if and only if
\[
U_{\mu^\ast}(\sigma)<\limsup_{\D\ni z\to\sigma}U_{\mu^\ast}(z)=+\infty.
\]
\end{enumerate}
\end{theorem}

As an application we can prove that $\sigma\in\de\D\setminus\{\tau\}$ is a {\sl super-repelling} boundary fixed point of $(\varphi_t)$ if and only if $\mu^\ast(\{\sigma\})=0$ and $U_{\mu^\ast}(\sigma)=+\infty$ (see Corollary~\ref{cor:super-repelling}).

It is known that $S(h)$ can be uncountable (see \cite[Example 11.3.4]{BCDbook}); moreover, it is an $F_\sigma$ set of first category in $\partial\mathbb{D}$ (see Section~6).
However, as a consequence of Theorem~\ref{Thm:main-intro}, we show that the set of discontinuities can be very large from the measure-theoretic point of view: in Proposition~\ref{prop:full-measure} we construct a non-elliptic semigroup, whose dual measure is a sum of atoms at a dense sequence of points of $\de\D$, such that $S(h)=S_u(h)$ and $m(S(h))=1$.

The situation for boundary fixed points is completely different. By Theorem~\ref{Thm:main-intro}(1), the set ${\rm Fix}(\varphi_t)$ of boundary fixed points of $(\varphi_t)$ is, up to the Denjoy-Wolff point, the set where the logarithmic potential of $\mu^\ast$ is infinite. Using classical results in potential theory due to Choquet \cite{Ch}, we characterize such sets:

\begin{theorem}\label{Thm:fix-intro}
Let $(\varphi_t)$ be a semigroup in $\D$, not the trivial group. Then ${\rm Fix}(\varphi_t)$ is a $G_\delta$ set of logarithmic capacity zero. Conversely, let $F\subset\de\D$ be a $G_\delta$ set of logarithmic capacity zero. Then for every $\tau\in\D$ there exists an elliptic semigroup with Denjoy-Wolff point $\tau$ such that ${\rm Fix}(\varphi_t)=F$, and, for every $\tau\in\de\D$, there exist a hyperbolic semigroup (with any prescribed spectral value $\lambda>0$), a parabolic semigroup of positive hyperbolic step and a parabolic semigroup of zero hyperbolic step, all with Denjoy-Wolff point $\tau$ and such that ${\rm Fix}(\varphi_t)=F\cup\{\tau\}$.
\end{theorem}

Theorem~\ref{Thm:fix-intro} follows at once from Theorem~\ref{thm:fixed-capacity}. The fact that ${\rm Fix}(\varphi_t)$ is a $G_\delta$ set of logarithmic capacity zero follows easily from known results, since $h$ has unrestricted limit $\infty$ at every boundary fixed point different from $\tau$ (see Section~\ref{sec:fixed-set}); the main content of Theorem~\ref{Thm:fix-intro} is thus the converse. A similar realization result for univalent functions, where the role of boundary fixed points is played by the zeros of the radial limits, is due to Danielyan and Totik \cite{DT}. Since Borel sets of logarithmic capacity zero have zero Lebesgue measure, in particular $m({\rm Fix}(\varphi_t))=0$ for every semigroup $(\varphi_t)$ other than the trivial group, in stark contrast with the set of discontinuities.

The paper is organized as follows. In Section~\ref{sec:IO} we study the inner-outer decomposition of semigroups and we give the proof of the Aharonov-Elin-Reich-Shoikhet formula. In Section~\ref{sec:measures} we introduce the measures $\mu$, $\mu^\ast$ and $\eta$, we prove \eqref{Eq:intro-limit} and we relate the height measure to the Koenigs function. In Section~\ref{sec:type} we characterize the type of a non-elliptic semigroup in terms of its measures. Section~\ref{sec:fixed} is devoted to boundary fixed points and contact arcs. In Section~\ref{sec:disc} we prove Theorem~\ref{Thm:main-intro} and we construct a semigroup whose set of discontinuities has full measure. Finally, in Section~\ref{sec:fixed-set} we prove Theorem~\ref{Thm:fix-intro}.

\smallskip 

{\bf Acknowledgement.} Part of this work was completed while the two last authors visited the previous institution (Rome ``Tor Vergata'') of the first-named author, and while the first author visited Seville for his lectures within the framework of the Mar\'ia Wonenburger SOMMa Lecture Series 2026---SOMMa Mathematics Network. The authors  sincerely wish to thank the respective institutions for their support.

\section{Inner-outer decomposition of semigroups and the Aharonov-Elin-Reich-Shoikhet formula}\label{sec:IO}

We denote by $\D\subset\C$ the unit disc, and, for $\zeta\in \C$ and $r>0$
\[
D(\zeta,r)=\{z\in\C: |z-\zeta|<r\}.
\]
Moreover, we denote by $m$ the normalized Lebesgue measure on $\de\D$ and, for $\zeta\in\de\D$ and $z\in\D$,
\[
P(\zeta,z):=\frac{\zeta+z}{\zeta-z},\qquad \Re P(\zeta,z)=\frac{1-|z|^2}{|\zeta-z|^2}.
\]
For a finite positive Borel measure $\nu$ on $\de\D$ we let
\[
P[\nu](z):=\int_{\de\D}\Re P(\zeta,z)\,d\nu(\zeta),\qquad z\in\D .
\]
If $g:\D\to\C$ is holomorphic and $\Re g\geq0$, by the Herglotz representation formula there exists a unique finite positive Borel measure $\Ma(g)$ on $\de\D$, the {\sl Herglotz measure} of $g$, such that
\[
g(z)=i\,\Im g(0)+\int_{\de\D}P(\zeta,z)\,d\Ma(g)(\zeta),\qquad z\in\D ,
\]
see \cite[Theorem~2.1.1]{BCDbook}. 
For $f$ belonging to the Hardy space  $H^p$, $p>0$,
we denote by $f^\ast$ its non-tangential boundary values, which exist $m$-a.e. on $\de\D$ (see, {\sl e.g.}, \cite[Theorem~2.2]{Du}). Every $f\in H^p$, $p>0$, $f\not\equiv0$, has a canonical factorization $f=IO$, unique up to unimodular constants, where $I$ is inner and $O$ is the outer function
\[
O(z):=\exp\left(\int_{\de\D}P(\zeta,z)\log|f^\ast(\zeta)|\,dm(\zeta)\right),
\]
see, {\sl e.g.}, \cite[Theorem~2.8]{Du}. In particular $O(0)>0$ and $\|f\|_\infty\leq1$ if and only if $|O(z)|\leq1$ for all $z\in \D$. 

The following fact should be well known but, for lack of references, we give a short proof.

\begin{lemma}\label{lem:univalent}
Let $f:\D\to\C$ be univalent. If $f$ has no zeros in $\D$, then the inner factor of $f$ is a unimodular constant. If $f(a)=0$ for some $a\in\D$, then the inner factor of $f$ is $e^{i\theta}\frac{z-a}{1-\overline{a}z}$ for some $\theta\in\R$.
\end{lemma}

\begin{proof}
Recall that univalent functions belong to $H^p$ for every $p<\frac{1}{2}$ (see, {\sl e.g.}, \cite[Theorem~3.16]{Du}). 

If $f$ has no zeros, then $1/f$ is univalent, hence $f, 1/f\in H^p$ for $p<1/2$. 

Next assume $f(a)=0$ for some $a\in \D$, and let $A(z):=\frac{z-a}{1-\overline az}$. Since $f$ is univalent, $a$ is the only zero and it is a simple zero. Thus, $g:=f/A$ is holomorphic and without zeros in $\D$, and $\|g\|_{H^p}=\|f\|_{H^p}$  for every $p>0$ because $A$ is an automorphism. Hence, $g\in H^p$ for every $p<\frac{1}{2}$. 

Now, let $\epsilon>0$ with $\overline{D(a,\epsilon)}\subset\D$.  By the Koebe $\frac{1}{4}$-Theorem (see, {\sl e.g.}, \cite[Theorem~3.4.4]{BCDbook}) applied to $\D\ni\zeta\mapsto f(a+\epsilon\zeta)$ we have $D(0,\delta)\subseteq f(D(a,\epsilon))$ for $\delta:=\epsilon|f'(a)|/4$. Since $f$ is injective, $|f|\geq\delta$ on $\D\setminus D(a,\epsilon)$. Hence $1/g=A/f$ is holomorphic in $\D$ and it is bounded on $\D\setminus D(a,\epsilon)$. Therefore $1/g\in H^\infty$. Thus $g$ and $1/g$ belong to $H^p$, for every $p<\frac{1}{2}$.

Now, if $k:\D\to \C$ is a holomorphic function such that $k, \frac{1}{k}\in H^p$ for some $p>0$, we can write  $k=I_1 O_1$ and $\frac{1}{k}=I_2 O_2$, the inner-outer decompositions. Hence,
\[
1\equiv k\cdot \frac{1}{k}=I_1I_2 O_1O_2. 
\]
Now, $I_1I_2$ is inner and $O_1O_2$ is outer and $|O_1^\ast O_2^\ast|=1$ $m$-a.e. on $\de\D$.  Thus $O_1 O_2$ is a unimodular constant.  It follows that $I_1$ and $I_2$ are invertible inner functions, thus constant. 
Applying the previous argument to $k=f$ (in case $f$ has no zeros in $\D$) and to $k=g=f/A$ (in case $f$ has zeros in $\D$) the conclusion follows.
\end{proof}

A {\sl semigroup in $\D$} is a continuous semigroup $(\varphi_t)$ of holomorphic self-maps of $\D$, that is a continuous semigroup morphism from the semigroup $([0,+\infty), +)$ endowed with the Euclidean topology to the semigroup $({\sf Hol}(\D,\D), \circ)$ of holomorphic self-maps of $\D$, with respect to the composition, and endowed with the topology of uniform convergence on compacta (see, {\sl e.g.},  \cite{BCDbook}). Its {\sl infinitesimal generator} is the holomorphic function $G:\D\to\C$ such that $\frac{\de\varphi_t(z)}{\de t}=G(\varphi_t(z))$ for all $z\in\D$ and $t\geq0$. Moreover, $\varphi_0(z)\equiv z$ and  $\varphi_t$ is univalent for every $t\geq 0$ (see, {\sl e.g.}, \cite[Theorem~8.1.17]{BCDbook}). Hence, by Lemma~\ref{lem:univalent}, for every $t\geq0$ we can write
\begin{equation}\label{eq:factorization}
\varphi_t=e^{i\theta_t}A_tO_t,
\end{equation}
where $O_t$ is the outer factor of $\varphi_t$, $|O_t|\leq1$, $O_t(0)>0$, and either $A_t\equiv1$, if $\varphi_t$ has no zeros in $\D$, or $A_t$ is the automorphism of $\D$ given by
\[
A_t(z):=\frac{z-a_t}{1-\overline{a_t}z},
\]
where $a_t\in\D$ is the (only) zero of $\varphi_t$ for $t\geq 0$.

\begin{lemma}\label{lem:zero}
Let $(\varphi_t)$ be a semigroup in $\D$ with infinitesimal generator $G$. Then there exists $t_1>0$ such that, for $0\leq t<t_1$, $\varphi_t$ has a unique simple zero $a_t\in\D$. Moreover, the map $[0,t_1)\ni t\mapsto a_t$ is of class $C^1$, $a_0=0$ and $\frac{da_t}{dt}\big|_{t=0}=-G(0)$.
\end{lemma}

\begin{proof}
Let $\Phi(t,z):=\varphi_t(z)$. By \cite[Theorem~10.1.4]{BCDbook}, $\de_t\Phi=G\circ\Phi$ and $\de_z\Phi=\varphi_t'(z)$ are continuous in $(t,z)$, so $\Phi$ is of class $C^1$. Since $\Phi(0,0)=0$ and $\de_z\Phi(0,0)=1$, the implicit function theorem gives a $C^1$ curve $t\mapsto a_t$ with $\Phi(t,a_t)=0$ and $\dot a_0=-\de_t\Phi(0,0)=-G(0)$. The zero is unique and simple since $\varphi_t$ is univalent.
\end{proof}

\begin{theorem}\label{thm:measure}
Let $(\varphi_t)$ be a semigroup in $\D$, with inner-outer decomposition given by \eqref{eq:factorization} and  infinitesimal generator $G$, and let $a:=G(0)$. For small $t>0$, let
\[
F_t:=e^{i\theta_t}O_t=\frac{\varphi_t}{A_t}.
\]
Then one can choose  $\theta_0=0$ and $t\mapsto\theta_t$  in such a way that the maps $t\mapsto\theta_t$ and $t\mapsto O_t(z)$, $z\in\D$, are differentiable at $t=0$, and the function
\[
q(z):=-\frac{\de F_t(z)}{\de t}\Big|_{t=0},\qquad z\in\D,
\]
is holomorphic in $\D$ with $\Re q\geq0$. Moreover:
\begin{enumerate}
\item $G(z)=a-\overline{a}z^2-zq(z)$ for all $z\in\D$;
\item $\frac{d\theta_t}{dt}\big|_{t=0}=-\Im q(0)$ and $\frac{\de O_t(z)}{\de t}\big|_{t=0}=-\int_{\de\D}P(\zeta,z)\,d\Ma(q)(\zeta)$;
\item the measures $-\frac1t\log|\varphi_t^\ast|\,dm$ converge weak-$\ast$ to $\Ma(q)$ as $t\to0^+$.
\end{enumerate}
\end{theorem}

\begin{proof}
By Lemma~\ref{lem:zero}, for $t$ small $a_t$ is of class $C^1$ and $|a_t|<1/4$. Fix $1/2<r<1$. Hence, $\min_{|z|=r}|{A_t}(z)|>0$ and $t\mapsto F_t(z)$ is $C^1$ on $|z|=r$. Therefore, for $0<\rho<r$ and for every $z\in \D$ such that $|z|<\rho$ by the Cauchy integral formula we have
\[
F_t(z)=\frac{1}{2\pi i}\int_{\partial D(0,r)}\frac{F_t(\zeta)}{\zeta-z}d\zeta.
\]
By the Lebesgue dominated convergence theorem, it follows that $t\mapsto F_t(z)$ is differentiable for $t\to 0^+$ uniformly on $\overline{D(0,\rho)}$. By the arbitrariness of $r$, it follows that $t\mapsto F_t(z)$ is differentiable for $t\to 0^+$ uniformly on compacta of $\D$ and  $\dot F_0:=\frac{\de F_t}{\de t}|_{t=0}$ is holomorphic in $\D$. 

In particular, since $|F_t(0)|=O_t(0)>0$ for all $t\geq 0$, it follows that $t\mapsto \frac{F_t(0)}{|F_t(0)|}=e^{i\theta_t}$ is differentiable for $t\to 0^+$. Since $e^{i\theta_0}=F_0(0)=1$, we can choose a branch of the logarithm so that $\theta_0=0$ and $t\mapsto \theta_t$ is continuous and differentiable for $t\to 0^+$. Then $t\mapsto O_t(z)=\frac{F_t(z)}{e^{i\theta_t}}$ is differentiable for $t\to 0^+$.

Since $\frac{\de A_t(z)}{\de t}|_{t=0}=-\dot a_0+\overline{\dot a_0}z^2=a-\overline az^2$ and $A_0=\id_\D$, $F_0\equiv1$, we have
\[
G(z)=\frac{\de}{\de t}\big(A_t(z)F_t(z)\big)\Big|_{t=0}=\frac{\de A_t(z)}{\de t}\Big|_{t=0}F_0(z)+A_0(z)\dot F_0(z)=a-\overline{a}z^2-zq(z),
\]
that is, (1). 

Now,  $|F_t|=|O_t|\leq1$ and $|F_0|\equiv1$, implying $\log|F_t(z)|\leq0=\log|F_0(z)|$. Hence $-\Re q(z)=\Re\dot F_0(z)=\frac{\de}{\de t}\log|F_t(z)|\big|_{t=0}\leq0$. Moreover, $F_t(0)=e^{i\theta_t}O_t(0)$, thus $\dot\theta_0=\Im\dot F_0(0)=-\Im q(0)$ and $\dot O_0=\dot F_0-i\dot\theta_0=-q+i\Im q(0)=-\int P(\zeta,\cdot)\,d\Ma(q)$, which is (2).

Let $\mu_t:=-\frac1t\log|\varphi_t^\ast|\,dm$. Since $|\varphi_t^\ast|=|O_t^\ast|\leq1$ $m$-a.e., it follows that $\mu_t$ is a positive measure. Since $O_t$ is outer, $\log|O_t(z)|=\int_{\partial \D}\Re P(\zeta,z)\log|O^\ast_t(\zeta)|\,dm(\zeta)$, hence
\[
\lim_{t\to0^+}\int_{\de\D}\Re P(\zeta,z)\,d\mu_t(\zeta)=-\lim_{t\to0^+}\frac{\log|O_t(z)|}{t}=-\Re\dot O_0(z)=\int_{\de\D}\Re P(\zeta,z)\,d\Ma(q)(\zeta)
\]
for all $z\in\D$. For $z=0$ this shows that the total masses of $\mu_t$ are bounded for $t$ small. By the Banach-Alaoglu theorem every sequence $t_n\to0^+$ has a subsequence along which $\mu_{t_n}$ converges weak-$\ast$ to a measure whose Poisson integral is $P[\Ma(q)]$; hence the limit is $\Ma(q)$, and (3) follows.
\end{proof}

Theorem~\ref{thm:measure} gives back the Aharonov-Elin-Reich-Shoikhet formula \cite{AERS} (see also \cite[Corollary~10.2.9]{BCDbook}).

\begin{corollary}\label{cor:AERS}
Let $(\varphi_t)$ be a semigroup in $\D$ with infinitesimal generator $G$. Then there exists a holomorphic function $q:\D\to\C$ with $\Re q\geq0$ such that
\[
G(z)=G(0)-\overline{G(0)}z^2-zq(z),\qquad z\in\D,
\]
and the Herglotz measure of $q$ is the weak-$\ast$ limit of $-\frac1t\log|\varphi_t^\ast|\,dm$ as $t\to0^+$.
\end{corollary}

The function $q$ is uniquely determined by $G$. Conversely, every function of the form $a-\overline az^2-zq(z)$, with $a\in\C$ and $\Re q\geq0$, is an infinitesimal generator \cite[Corollary~10.2.9]{BCDbook}.

\section{Measures of a semigroup}\label{sec:measures}

Let $(\varphi_t)$ be a semigroup in $\D$ with infinitesimal generator $G$, which is not the trivial group given by $\varphi_t=\id_\D$ for all $t\geq 0$, and let $\tau\in\oD$ be its Denjoy-Wolff point. The semigroup is {\sl elliptic} if $\tau\in\D$ and {\sl non-elliptic} if $\tau\in\de\D$. By the Berkson-Porta formula \cite{Ber-Por}, \cite[Theorem~10.1.10]{BCDbook}, there exists a holomorphic function $p:\D\to\C$ with $\Re p\geq0$, the {\sl Berkson-Porta function} of $(\varphi_t)$, such that
\begin{equation}\label{eq:BP}
G(z)=(\overline\tau z-1)(z-\tau)\,p(z),\qquad z\in\D .
\end{equation}
\begin{remark}\label{Rem:groups}
Clearly $p\equiv 0$ if and only if $(\varphi_t)$ is the trivial group. By \cite[Corollary~10.3.2]{BCDbook}, $(\varphi_t)$ is an elliptic or parabolic group if and only if $p(z)=ia$ for some $a\in\R\setminus\{0\}$. Moreover, $(\varphi_t)$ is a hyperbolic group if and only if $p(z)=\frac{\lambda}{\sigma-\tau}\frac{(z-\sigma)}{(\overline\tau z-1)}$ for some $\lambda>0$ and $\sigma\in\partial\D\setminus\{\tau\}$. 
\end{remark}

We let
\[
B(z):=(\overline\tau z-1)(z-\tau),
\]
and we use repeatedly that $B(0)=\tau$, so that $G(0)=\tau p(0)$, and that
\begin{equation}\label{eq:BP-boundary}
B(\zeta)=-\zeta|\zeta-\tau|^2,\qquad \zeta\in\de\D .
\end{equation}

\begin{definition}\label{def:measures}
Let $(\varphi_t)$ be a semigroup in $\D$, not the trivial group, with Berkson-Porta function $p$. The {\sl measure} of $(\varphi_t)$ is
\[
\mu:=\Ma(p),
\]
and its {\sl dual measure} is
\[
\mu^\ast:=\Ma(1/p).
\]
\end{definition}

Thus
\[
p(z)=i\,\Im p(0)+\int_{\de\D}P(\zeta,z)\,d\mu(\zeta),\qquad \frac1{p(z)}=i\,\Im\frac1{p(0)}+\int_{\de\D}P(\zeta,z)\,d\mu^\ast(\zeta),
\]
$\mu(\de\D)=\Re p(0)$ and $\mu^\ast(\de\D)=\Re\frac{1}{p(0)}$. 

Given $\tau$, the semigroup is determined by $\mu$ and $\Im p(0)$, and conversely every finite non-negative Borel  measure $\mu$ and every $\Im p(0)\in\R$, with $(\mu, \Im p(0))\neq (0,0)$ define, through \eqref{eq:BP}, a semigroup with Denjoy-Wolff point $\tau$. The same holds for $\mu^\ast$ and $\Im\frac{1}{p(0)}$. 

\begin{remark}\label{Rem:group-meas}
By Remark~\ref{Rem:groups}, if $(\varphi_t)$ is either an elliptic or a parabolic group, then $\mu=\mu^\ast=0$, while, if $(\varphi_t)$ is a hyperbolic group then  $\mu=\frac\lambda2\delta_\tau$ and $\mu^\ast=\frac{|\sigma-\tau|^2}{2\lambda}\delta_\sigma$.
\end{remark}

The measure $\mu$ is related to the outer factors of the iterates as follows.

\begin{corollary}\label{cor:measure-limit}
Let $(\varphi_t)$ be a semigroup in $\D$ with Denjoy-Wolff point $\tau\in\oD$ and measure $\mu$. Then
\[
-\frac1t\log|\varphi_t^\ast|\,dm\ \longrightarrow\ |\zeta-\tau|^2\mu\qquad\hbox{weak-$\ast$, as $t\to0^+$}.
\]
\end{corollary}

\begin{proof}
By Theorem~\ref{thm:measure} it is enough to show that $\Ma(q)=|\zeta-\tau|^2\mu$. Since $B(z)=\overline\tau z^2-(1+|\tau|^2)z+\tau$ and $G(0)=\tau p(0)$,
\[
q(z)=\frac{G(0)-\overline{G(0)}z^2-G(z)}{z}=\frac{\tau\big(p(0)-p(z)\big)}{z}+(1+|\tau|^2)p(z)-\overline\tau z\big(p(z)+\overline{p(0)}\big).
\]
For $z=r\zeta$, $\zeta\in\de\D$, we have $q(r\zeta)=c_r(\zeta)p(r\zeta)+e_r(\zeta)$, where
\[
c_r(\zeta):=1+|\tau|^2-\frac{\tau\overline\zeta}r-\overline\tau r\zeta,\qquad e_r(\zeta):=\frac{\tau p(0)\overline\zeta}r-\overline\tau\,\overline{p(0)}r\zeta .
\]
 Now $\Re e_r=(\frac1r-r)\Re(\tau p(0)\overline\zeta)\to0$ uniformly, $c_r\to|\zeta-\tau|^2$ uniformly, and $|\Im c_r|\leq\frac1r-r$. Let $\psi\in C(\de\D)$. Since $\Re q(r\cdot)\,dm\to\Ma(q)$ and $\Re p(r\cdot)\,dm\to\mu$ weak-$\ast$, with bounded masses,
\[
\int_{\partial\D}\psi\,d\Ma(q)=\int_{\partial\D}\psi\,|\zeta-\tau|^2d\mu-\lim_{r\to1}\int_{\partial\D}\psi\,\Im c_r\,\Im p(r\cdot)\,dm .
\]
Write $p(z)=p (0)+\sum_{n\geq1}a_nz^n$. Since $P(\xi,z)=1+2\sum_{n\geq1}\overline\xi^nz^n$, we have $a_n=2\int_{\de\D}\overline\xi^n\,d\mu(\xi)$, hence $|a_n|\leq2\mu(\de\D)$. Thus
\[
\|\Im p(r\cdot)\|_{L^2(m)}\leq|p(0)|+2\mu(\de\D)(1-r^2)^{-1/2},
\]
and then $\lim_{r\to1}\int_{\partial\D}\psi\,\Im c_r\,\Im p(r\cdot)\,dm=0$.
\end{proof}

\begin{remark}
Let $(\varphi_t)$ be non-elliptic and let $\mu_t$ be the Aleksandrov-Clark measure of $\varphi_t$ at $\tau$, that is, $\Re\frac{\tau+\varphi_t}{\tau-\varphi_t}=P[\mu_t]$. Since $\frac{\de}{\de t}\frac{\tau+\varphi_t}{\tau-\varphi_t}\big|_{t=0}=\frac{2\tau G}{(\tau-z)^2}=2p$, the measures $\frac1t(\mu_t-\delta_\tau)$ converge weak-$\ast$ to $2\mu$ as $t\to0^+$ \cite[Proposition~1.2]{BCD08}. The behaviour of $\mu_t$ as $t\to+\infty$ is described by Gallardo-Guti\'errez and Nieminen \cite{GN}.
\end{remark}

The boundary values of $G$ determine the absolutely continuous parts of $\mu$ and $\mu^\ast$, while the singular part of $\mu$ lives where $G$ tends radially to $\infty$ and the singular part of $\mu^\ast$ where $G$ tends radially to $0$. 

\begin{proposition}\label{prop:boundary-values}
Let $(\varphi_t)$ be a semigroup in $\D$, not the trivial group, with infinitesimal generator $G$, Denjoy-Wolff point $\tau\in\overline{\D}$, measure $\mu$ and dual measure $\mu^\ast$, and let $\mu=\mu_a+\mu_s$ and $\mu^\ast=\mu^\ast_a+\mu^\ast_s$ be the Lebesgue decompositions with respect to $m$. Then
\[
\frac{d\mu_a}{dm}(\zeta)=-\frac{\Re\big(\overline\zeta G^\ast(\zeta)\big)}{|\zeta-\tau|^2},\qquad \frac{d\mu^\ast_a}{dm}(\zeta)=-\frac{|\zeta-\tau|^2\,\Re\big(\overline\zeta G^\ast(\zeta)\big)}{|G^\ast(\zeta)|^2}.
\]
Moreover, if $E_\infty:=\{\zeta\in\de\D:\lim_{r\to1}|G(r\zeta)|=\infty\}$ then 
\[
\mu_s(\de\D\setminus(E_\infty\cup\{\tau\}))=0.
\]
Similarly, if $E_0:=\{\zeta\in\de\D\setminus\{\tau\}:\lim_{r\to1}G(r\zeta)=0\}$ then
\[
\mu_s^\ast(\partial \D\setminus (E_0\cup\{\tau\}))=0.
\]
\end{proposition}

\begin{proof}
The functions $p$ and $1/p$ have positive real part, so they have finite non-tangential limits $m$-a.e. on $\de\D$, the density of the absolutely continuous part of their Herglotz measures is the real part of their boundary values (see, {\sl e.g.}, \cite[Theorem~11.24]{Ru}), and the singular parts are carried by the sets where the real parts tend to $+\infty$ along radii (see, {\sl e.g.}, \cite[Theorem~7.15]{Ru}). Hence $p^\ast\in\C\setminus\{0\}$ $m$-a.e., and by \eqref{eq:BP-boundary} $p^\ast=-\overline\zeta G^\ast/|\zeta-\tau|^2$. Therefore $\frac{d\mu_a}{dm}=\Re p^\ast$ and $\frac{d\mu^\ast_a}{dm}=\Re\frac1{p^\ast}=\frac{\Re p^\ast}{|p^\ast|^2}$ are as stated. If $\Re p(r\zeta)\to+\infty$ and $\zeta\neq\tau$, then $|G(r\zeta)|=|B(r\zeta)||p(r\zeta)|\to\infty$; if $\Re\frac1{p(r\zeta)}\to+\infty$ and $\zeta\neq\tau$, then $G(r\zeta)\to0$.
\end{proof}

\noindent{\bf The height measure.} From now on in this section $(\varphi_t)$ is non-elliptic. Its {\sl Koenigs function} is the univalent function $h:\D\to\C$ such that $h(0)=0$ and
\[
h\circ\varphi_t=h+t,\qquad t\geq0,
\]
so that $h'=1/G$. Its image $\Omega:=h(\D)$, the {\sl Koenigs domain}, satisfies $\Omega+t\subseteq\Omega$ for $t\geq0$, and there exist an open interval $I\subseteq\R$ and an upper semicontinuous function $\psi:I\to[-\infty,+\infty)$, the {\sl defining function} of $\Omega$, such that
\[
\Omega=\{x+iy:\ y\in I,\ x>\psi(y)\},
\]
see \cite{BCDbook, BGY} (the book \cite{BCDbook} uses the convention $h\circ\varphi_t=h+it$). The non-tangential limit $h^\ast(\sigma)\in\C\cup\{\infty\}$ exists at every $\sigma\in\de\D$ \cite[Corollary~11.1.7]{BCDbook}. 
\begin{definition}\label{def:height}
Let $(\varphi_t)$ be a non-elliptic semigroup in $\D$, with Denjoy-Wolff point $\tau\in\partial\D$ and dual measure $\mu^\ast$. The {\sl height measure} of $(\varphi_t)$ is the measure on $\de\D\setminus\{\tau\}$
\[
\eta:=\frac{2\pi}{|\zeta-\tau|^2}\,\mu^\ast ,
\]
and its total mass is
\[
\eta_{\rm tot}:=\eta(\de\D\setminus\{\tau\})\in [0,+\infty].
\]
\end{definition}

The height measure is finite on compact subsets of $\de\D\setminus\{\tau\}$. 
\begin{definition}
Let $(\varphi_t)$ be a non-elliptic semigroup in $\D$ with Denjoy-Wolff point $\tau\in\partial\D$ and let $h$ be its Koenigs function. For $\sigma\in \partial\D\setminus\{\tau\}$ we let
\[
(\Im h)^\ast(\sigma):=\lim_{r\to1^-}\Im h(r\sigma).
\]
\end{definition}

Recall  that the non-tangential limit $h^\ast(\sigma):=\angle\lim_{z\to\sigma}h(z)$  exists in $\C\cup\{\infty\}$ for all $\sigma\in \partial\D$. In particular, if $h^\ast(\sigma)\in\C$ then $(\Im h)^\ast(\sigma)$ exists with finite value. In case $h^\ast(\sigma)=\infty$ then $(\Im h)^\ast(\sigma)$  exists finitely by \cite[Proposition~13.6.1, Theorem~13.6.6, and Corollary~13.6.7]{BCDbook} (for groups this can be checked directly).  More precisely, for $\sigma\neq \tau$, $\lim_{z\to \sigma}\Im h(z)$ exists if $\sigma$ is a super-repelling fixed point. While if $\sigma$ is a boundary regular fixed point then for every sequence $\{z_n\}$ converging to $\sigma$ with an angle $\gamma\in (-\pi/2,\pi/2)$ at $\sigma$,  $\lim_{n\to \infty}\Im h(z_n)$ exists finitely and depends only on $\gamma$, that is, in this case, $\angle\lim_{z\to \sigma}\Im h(z)$ does not exist but $(\Im h)^\ast(\sigma)$ does.

The next result shows that $\Im h$ extends to $\de\D\setminus\{\tau\}$ as a non-increasing function, which is, up to a constant, the distribution function of $-\eta$. To this aim, we need to fix a notation. For $\zeta_1,\zeta_2\in\de\D$, $\zeta_1\neq\zeta_2$, we denote by $(\zeta_1,\zeta_2)$ the open arc of $\de\D$ from $\zeta_1$ to $\zeta_2$ in the counterclockwise direction, and, if $\zeta_1,\zeta_2\in\de\D\setminus\{\tau\}$, we write $\zeta_1\prec\zeta_2$ if $\tau\notin(\zeta_1,\zeta_2)$. Thus, if $\zeta_j=\tau e^{i\theta_j}$ with $\theta_j\in(0,2\pi)$, then $\zeta_1\prec\zeta_2$ if and only if $\theta_1<\theta_2$.

\begin{theorem}\label{thm:heights}
Let $(\varphi_t)$ be a non-elliptic semigroup in $\D$, with Denjoy-Wolff point $\tau\in\partial\D$, Koenigs function $h$, dual measure $\mu^\ast$ and height measure $\eta$. Then, if $\zeta_1,\zeta_2\in\de\D\setminus\{\tau\}$ and $\zeta_1\prec\zeta_2$, we have
\begin{equation}\label{eq:heights}
(\Im h)^\ast(\zeta_2)-(\Im h)^\ast(\zeta_1)=-\eta\big((\zeta_1,\zeta_2)\big)-\tfrac12\,\eta(\{\zeta_1\})-\tfrac12\,\eta(\{\zeta_2\}).
\end{equation}
The function $(0,2\pi)\ni\theta\mapsto(\Im h)^\ast(\tau e^{i\theta})$ is non-increasing, and it is constant on an open interval $J\subset(0,2\pi)$ if and only if $\mu^\ast(\{\tau e^{i\theta}:\theta\in J\})=0$.
\end{theorem}

\begin{proof}
By definition, for $z\in \D$
\[
\frac{1}{p(z)}=i\,\Im \frac{1}{p}(0)+\int_{\de\D}P(\xi,z)\,d\mu^\ast(\xi),\qquad z\in\D,
\]
and $h'=\frac{1}{G}=\frac{1}{pB}$, with $B(z)=\overline\tau(z-\tau)^2$.

Fix $0<\theta_1<\theta_2<2\pi$ and let $\zeta_j:=\tau e^{i\theta_j}$, $j=1,2$, so that $\zeta_1\prec\zeta_2$. For $z=r\tau e^{i\theta}$, $0<r<1$, we have $\frac{\de}{\de\theta}h(r\tau e^{i\theta})=izh'(z)=\frac{k(z)}{p(z)}$, where
\[
k(z):=\frac{iz}{B(z)}=\frac{i\tau z}{(z-\tau)^2}.
\]
Hence
\begin{equation}\label{eq:Imh-difference}
\begin{split}
\Im h(r\zeta_2)-\Im h(r\zeta_1)&=\int_{\theta_1}^{\theta_2}\big(\Im k\,\Re \frac{1}{p}\big)(r\tau e^{i\theta})\,d\theta\\&+\int_{\theta_1}^{\theta_2}\big(\Re k\,\Im \frac{1}{p}\big)(r\tau e^{i\theta})\,d\theta=:I_1(r)+I_2(r).
\end{split}
\end{equation}
The  function $k$ is holomorphic in $\C\setminus\{\tau\}$ and, by \eqref{eq:BP-boundary}, $k(\zeta)=-i/|\zeta-\tau|^2$ for $\zeta\in\de\D\setminus\{\tau\}$. Let $g(\theta):=-1/|\tau e^{i\theta}-\tau|^2$. Since the compact set $\{s\tau e^{i\theta}:\ \frac12\leq s\leq1,\ \theta_1\leq\theta\leq\theta_2\}$ does not contain $\tau$, there is $C>0$ such that, for $\frac12\leq r<1$ and $\theta_1\leq\theta\leq\theta_2$,
\begin{equation}\label{Eq:estim-k-re-im}
|\Re k(r\tau e^{i\theta})|\leq C(1-r),\qquad |\Im k(r\tau e^{i\theta})-g(\theta)|\leq C(1-r).
\end{equation}

Now, as in the proof of Corollary~\ref{cor:measure-limit},
\[
\int_0^{2\pi}|\Im \frac{1}{p}(r\tau e^{i\theta})|\,d\theta\leq2\pi\|\frac{1}{p}(r\,\cdot)\|_{L^2(m)}\leq2\pi\big(|\frac{1}{p}(0)|+2\mu^\ast(\de\D)(1-r^2)^{-1/2}\big).
\]
Therefore $|I_2(r)|\leq2\pi C(1-r)\big(|\frac{1}{p}(0)|+2\mu^\ast(\de\D)(1-r^2)^{-1/2}\big)$, which implies 
\[
\lim_{r\to 1^-}I_2(r)=0.
\]

Now, $\Re \frac{1}{p}(z)=\int_{\de\D}\frac{1-|z|^2}{|\xi-z|^2}\,d\mu^\ast(\xi)$ and $|\xi-r\tau e^{i\theta}|=|\tau e^{i\theta}-r\xi|$ for $\xi\in\de\D$ and Fubini's theorem gives 
\[
I_1(r)=2\pi\int_{\de\D}  P[u_r](r\xi) d\mu^\ast,
\]
 where $u_r(\tau e^{i\theta}):=\Im k(r\tau e^{i\theta})$ for $\theta\in[\theta_1,\theta_2]$, $u_r:=0$ on the rest of $\de\D$, and $P[u_r](w)$ is the Poisson integral of $u_r$. Let $u(\tau e^{i\theta}):=g(\theta)$ for $\theta\in [\theta_1, \theta_2]$ and $u=0$ on the rest of $\partial \D$. By the second inequality in \eqref{Eq:estim-k-re-im}, we have $\sup |u_r-u|\leq C(1-r)$. Hence, $|P[u_r](r\zeta)-P[u](r\zeta)|\leq C(1-r)$ for all $\zeta\in\partial\D$. Therefore, (see, {\sl e.g.}, \cite[Theorem~1.6.2]{BCDbook}) 
\[
\lim_{r\to1^-}P[u_r](r\xi)=\lim_{r\to 1^-} P[u](r\xi)=\begin{cases}
-\dfrac{1}{|\xi-\tau|^2} & \hbox{if } \xi\in(\zeta_1,\zeta_2),\\[2mm]
-\dfrac{1}{2\, |\xi-\tau|^2} & \hbox{if } \xi\in\{\zeta_1,\zeta_2\},\\[2mm]
0 & \hbox{otherwise}.
\end{cases}
\]
By Lebesgue's dominated convergence theorem and the definition of $\eta$,
\[
\lim_{r\to1^-}I_1(r)=-\eta\big((\zeta_1,\zeta_2)\big)-\tfrac12\,\eta(\{\zeta_1\})-\tfrac12\,\eta(\{\zeta_2\}).
\]
Therefore from \eqref{eq:Imh-difference}, we have  for all $\zeta_1,\zeta_2\in\de\D\setminus\{\tau\}$ with $\zeta_1\prec\zeta_2$
\begin{equation*}
\begin{split}
(\Im h)^\ast(\zeta_2)-(\Im h)^\ast(\zeta_1)&=\lim_{r\to1^-}\big(\Im h(r\zeta_2)-\Im h(r\zeta_1)\big)\\&=-\eta\big((\zeta_1,\zeta_2)\big)-\tfrac12\,\eta(\{\zeta_1\})-\tfrac12\,\eta(\{\zeta_2\}),
\end{split}
\end{equation*}
and \eqref{eq:heights} follows. 

The right-hand side of \eqref{eq:heights} is non-positive, so $\theta\mapsto(\Im h)^\ast(\tau e^{i\theta})$ is non-increasing. If $\mu^\ast(A)=0$ for an open arc $A\subset\de\D\setminus\{\tau\}$, then $\eta$ vanishes on $A$ and $(\Im h)^\ast$ is constant on $A$ by \eqref{eq:heights}. Conversely, if $\mu^\ast(A)>0$, then either $\eta$ has an atom $a\in A$, and then $(\Im h)^\ast(\zeta_2)-(\Im h)^\ast(\zeta_1)\leq-\eta(\{a\})<0$ for $\zeta_1\prec a\prec\zeta_2$ in $A$, or $\eta$ has no atoms in $A$ and $\eta((\zeta_1,\zeta_2))>0$ for some $\zeta_1\prec\zeta_2$ in $A$; in both cases $(\Im h)^\ast$ is not constant on $A$.
\end{proof}

\begin{remark}
If $(\varphi_t)$ is a parabolic group, its Koenigs domain is a half-plane, and $(\Im h)^*$ is constant on $\partial\D\setminus\{\tau\}$. Since $\mu^\ast=0$  (see Remark~\ref{Rem:group-meas}), this is coherent with the previous theorem. 

In case $(\varphi_t)$ is a hyperbolic group  the Koenigs domain is a strip and hence, there is $\sigma\in \partial\D\setminus\{\tau\}$ such that, if we write $\partial\D\setminus\{\tau,\sigma\}=A_1\cup A_2$, with $\zeta_1\prec\zeta_2$ for (any) $\zeta_1\in A_1$ and $\zeta_2\in A_2$ then $h$ extends holomorphically through $A_1$ and $A_2$, $\Im h\equiv b_1$ for some $b_1>0$ on $A_1$ and $\Im h\equiv -b_2$ for some $b_2>0$ on $A_2$. By Remark~\ref{Rem:group-meas}, $\mu^\ast=\frac{|\sigma'-\tau|^2}{2\lambda}\delta_{\sigma'}$ where  $\sigma'\in \partial\D\setminus\{\tau\}$ is the repelling fixed point of the group, so that $\eta=\frac{\pi}{\lambda}\delta_{\sigma'}$. By the previous theorem,  $\sigma'=\sigma$ and $b_2+b_1=\eta(\{\sigma\})=\frac{\pi}{\lambda}$, the width of the strip. 
\end{remark}

\section{The type of a semigroup in terms of its measure}\label{sec:type}

Recall that a non-elliptic semigroup $(\varphi_t)$ with Denjoy-Wolff point $\tau$ has a {\sl spectral value} $\lambda\geq0$, defined by $\angle\lim_{z\to\tau}\varphi_t'(z)=e^{-\lambda t}$ \cite[Section~8.3]{BCDbook}; the semigroup is {\sl hyperbolic} if $\lambda>0$ and {\sl parabolic} if $\lambda=0$. A parabolic semigroup is of {\sl positive hyperbolic step} if $\bigcup_{t\geq0}(\Omega-t)$ is a half-plane, and of {\sl zero hyperbolic step} if $\bigcup_{t\geq0}(\Omega-t)=\C$, that is, if $I=\R$. In the hyperbolic case $\bigcup_{t\geq0}(\Omega-t)$ is a strip of width $\pi/\lambda$ \cite[Theorem~9.4.10]{BCDbook}.

In this section $(\varphi_t)$ is a non-elliptic semigroup in $\D$ with Denjoy-Wolff point $\tau$, Berkson-Porta function $p$, measure $\mu$, dual measure $\mu^\ast$ and height measure $\eta$. Let
\[
A^\pm:=\{\zeta\in\de\D:\ \pm\Im(\overline\tau\zeta)>0\}
\]
be the two open half-circles with end points $\tau$ and $-\tau$. We do not exclude groups: if $(\varphi_t)$ is a parabolic group, then $\mu=\mu^\ast=0$, and if it is a hyperbolic group, then $\mu$ and $\mu^\ast$ are given by Remark~\ref{Rem:group-meas}. For $\zeta\in\de\D\setminus\{\tau\}$ we have $iP(\zeta,\tau)=i\frac{\zeta+\tau}{\zeta-\tau}\in\R$; more precisely, if $\zeta=\tau e^{i\theta}$ with $\theta\in(0,2\pi)$, then
\begin{equation}\label{eq:cot}
i\,\frac{\zeta+\tau}{\zeta-\tau}=\cot\frac\theta2 .
\end{equation}
Hence the function $\zeta\mapsto i\frac{\zeta+\tau}{\zeta-\tau}$ is positive on $A^+$, negative on $A^-$, and $\big|i\frac{\zeta+\tau}{\zeta-\tau}\big|\leq\frac2{|\zeta-\tau|}\leq\frac4{|\zeta-\tau|^2}$. 

\begin{definition}\label{def:beta}
Let $(\varphi_t)$ be a non-elliptic semigroup in $\D$ with Denjoy-Wolff point $\tau$, Berkson-Porta function $p$, dual measure $\mu^\ast$ and height measure $\eta$, and assume that 
\[
\hbox{either \ } \int_{A^+}\left| i\frac{\zeta+\tau}{\zeta-\tau} \right|d\mu^\ast(\zeta)<+\infty \quad\hbox{ or\ } \int_{A^-}\left| i\frac{\zeta+\tau}{\zeta-\tau} \right|d\mu^\ast(\zeta)<+\infty.
\]
Then we let
\[
\beta:=\int_{\de\D\setminus\{\tau\}}i\frac{\zeta+\tau}{\zeta-\tau}d\mu^\ast(\zeta)-\Im\frac1{p(0)}\in[-\infty,+\infty].
\]
\end{definition}

\begin{remark}\label{Rem:beta-welldef}
If either $\eta(A^-)<+\infty$ or $\eta(A^+)<+\infty$ (or both) then $\beta$ is well defined. Indeed, 
\[
\int_{A^\pm}\left|i\,\frac{\zeta+\tau}{\zeta-\tau}\right|d\mu^\ast(\zeta)\leq 4 \int_{A^\pm}\frac{d\mu^\ast(\zeta)}{|\zeta-\tau|^2}=\frac{2}{\pi}\eta(A^\pm).
\]
Moreover, $i\,\frac{\zeta+\tau}{\zeta-\tau}$ vanishes at $-\tau$, it is positive on $A^+$ and negative on $A^-$. Hence, $\beta<+\infty$ ({\sl respectively}, $\beta>-\infty$) if $\eta(A^+)<+\infty$ ({\sl respect.}, $\eta(A^-)<+\infty$). Finally, $\beta\in \R$ if $\eta_{\rm tot}<+\infty$.
\end{remark}

\begin{lemma}\label{lem:h-explicit}
Let $(\varphi_t)$ be a non-elliptic semigroup in $\D$ with Denjoy-Wolff point $\tau\in\partial\D$, Berkson-Porta function $p$, Koenigs function $h$, dual measure $\mu^\ast$ and height measure $\eta$, and assume that
\begin{equation}\label{eq:weak-hyp}
\int_{\de\D}\frac{d\mu^\ast(\zeta)}{|\zeta-\tau|}<+\infty.
\end{equation}
Then $\mu^\ast(\{\tau\})=0$ and the function $\zeta\mapsto i\,\frac{\zeta+\tau}{\zeta-\tau}$ is in $L^1(\mu^\ast)$. Hence  $\beta\in\R$ and
\[
\angle\lim_{z\to\tau}\frac{1}{p(z)}=-i\beta.
\]
Moreover for every $z\in \D$ we have $\log\frac{1-\overline\zeta z}{1-\overline\tau z}\in L^1(\eta)$ and
\[
h(z)=\frac1\pi\int_{\de\D}\log\frac{1-\overline\zeta z}{1-\overline\tau z}\,d\eta(\zeta)-i\beta\,\frac{\overline\tau z}{1-\overline\tau z}.
\]
\end{lemma}

\begin{proof}
Since $|\zeta-\tau|^{-1}$ equals to $\infty$ at $\tau$, it follows that $\mu^\ast(\{\tau\})=0$. Since $\big|i\frac{\zeta+\tau}{\zeta-\tau}\big|\leq\frac2{|\zeta-\tau|}$, the integral defining $\beta$ converges absolutely, and
\[
-i\beta=i\,\Im\frac1{p(0)}+\int_{\de\D}P(\zeta,\tau)\,d\mu^\ast(\zeta).
\]
For $z$ in a Stolz angle at $\tau$ there is $C>0$ with $|\zeta-\tau|\leq C|\zeta-z|$, hence $|P(\zeta,z)|\leq\frac{2C}{|\zeta-\tau|}$. By dominated convergence, $\frac1{p(z)}\to-i\beta$ as $z\to\tau$ in a Stolz angle.

Next, $B(w)=\overline\tau(w-\tau)^2$, so that $\frac1{B(w)}=\frac{\tau}{(w-\tau)^2}$. For $\zeta\in\de\D\setminus\{\tau\}$ and $w\in\D$, since $\frac{2\tau\zeta}{(\zeta-\tau)^2}=-\frac2{|\zeta-\tau|^2}$, a direct computation gives
\begin{equation}\label{eq:PB}
\frac{P(\zeta,w)}{B(w)}=\frac{2}{|\zeta-\tau|^2}\left(\frac1{w-\zeta}-\frac1{w-\tau}\right)+\frac{\tau P(\zeta,\tau)}{(w-\tau)^2}.
\end{equation}
For $w$ in the segment $[0,z]$ the right-hand side is bounded by $C_z|\zeta-\tau|^{-1}$, because $\frac1{w-\zeta}-\frac1{w-\tau}=\frac{\zeta-\tau}{(w-\zeta)(w-\tau)}$. Moreover, $\int_0^z\big(\frac1{w-\zeta}-\frac1{w-\tau}\big)dw=\log\frac{1-\overline\zeta z}{1-\overline\tau z}$, with principal logarithms, and $\int_0^z\frac{\tau\,dw}{(w-\tau)^2}=\frac{\overline\tau z}{1-\overline\tau z}$. Since $h'=\frac{1/p}{B}=i\,\Im\frac1{p(0)}\frac{\tau}{(w-\tau)^2}+\int_{\de\D}\frac{P(\zeta,w)}{B(w)}\,d\mu^\ast(\zeta)$ and $h(0)=0$, we integrate \eqref{eq:PB} from $0$ to $z$. By \eqref{eq:weak-hyp} we can apply Fubini's theorem, and we obtain the stated formula.
\end{proof}

\begin{lemma}\label{lem:below}
Let $(\varphi_t)$ be a non-elliptic semigroup in $\D$ with Denjoy-Wolff point $\tau\in\partial\D$, Koenigs function $h$, dual measure $\mu^\ast$ and height measure $\eta$. Then:
\begin{enumerate}
\item $\Im h$ is bounded from below if and only if $\mu^\ast(\{\tau\})=0$, $\eta(A^-)<+\infty$ and $\beta\leq0$;
\item $\Im h$ is bounded from above if and only if $\mu^\ast(\{\tau\})=0$, $\eta(A^+)<+\infty$ and $\beta\geq0$.
\end{enumerate}
\end{lemma}

\begin{proof} We only prove (1), as (2) is similar.

{\sl Step 1: if $\mu^\ast(\{\tau\})>0$, then $\Im h$ is unbounded from above and from below.} By definition we have
\[
\frac{1}{p(z)}=\mu^\ast(\{\tau\}) P(\tau, z)+\int_{\de\D\setminus\{\tau\}}P(\zeta,z)\,d\mu^\ast(\zeta)+i\Im\frac1{p(0)}=:\mu^\ast(\{\tau\}) P(\tau, z)+g(z).
\]
Fix $\alpha\in(-\frac\pi2,\frac\pi2)$ and let $z_s:=\tau(1-se^{i\alpha})$ for $0<s\leq s_0$. The points $z_s$ lie in a Stolz angle at $\tau$, so $|(\tau-z_s)P(\zeta,z_s)|\leq C$ for all $\zeta\in\de\D$, and $(\tau-z_s)P(\zeta,z_s)\to0$ for $\zeta\neq\tau$. By the dominated convergence theorem, $s\,g(z_s)\to0$ as $s\to0^+$. Since $B(z_s)=\tau s^2e^{2i\alpha}$ and $P(\tau,z_s)=\frac{2-se^{i\alpha}}{se^{i\alpha}}$, we get
\[
\frac d{ds}h(z_s)=-\tau e^{i\alpha}\,\frac{1}{p(z_s)}\frac{1}{B(z_s)}=-\frac{2\mu^\ast(\{\tau\})\,e^{-2i\alpha}}{s^3}+o(s^{-3}),
\]
and, integrating, $h(z_s)=\mu^\ast(\{\tau\})e^{-2i\alpha}s^{-2}+o(s^{-2})$ as $s\to0^+$. Thus 
\[
\Im h(z_s)=-\mu^\ast(\{\tau\})\sin(2\alpha)s^{-2}+o(s^{-2}),
\]
which tends to $-\infty$ for $\alpha=\frac\pi4$ and to $+\infty$ for $\alpha=-\frac\pi4$.

{\sl Step 2: if $\eta(A^-)<+\infty$, then $\lim_{r\to1^-}(1-r)\Im h(r\tau)=-\beta\in[-\infty,+\infty)$.}
For $\zeta=\tau e^{i\varphi}$ and $0<s<1$ we have $P(\tau,s\tau)=\frac{1+s}{1-s}\in\R$ and, for $\zeta\neq\tau$,
\[
\Im P(\zeta,s\tau)=-\frac{2s\sin\varphi}{|\zeta-s\tau|^2}=-\frac{2\sin\varphi}{|\zeta-\tau|^2+(1-s)^2/s}.
\]
Thus $|\Im P(\zeta,s\tau)|$ increases with $s$ to $\frac{2|\sin\varphi|}{|\zeta-\tau|^2}=\big|i\frac{\zeta+\tau}{\zeta-\tau}\big|$, with $\Im P(\zeta,s\tau)\leq0$ on $A^+$ and $\geq0$ on $A^-$. Taking imaginary parts in the Herglotz representation of $1/p$ and applying the monotone convergence theorem on $A^+$ and on $A^-$ separately, where the limit on $A^-$ is finite since $\big|i\frac{\zeta+\tau}{\zeta-\tau}\big|\leq\frac4{|\zeta-\tau|^2}$ and $\eta(A^-)<+\infty$, we get
\[
\Im\frac1{p(s\tau)}=\Im\frac1{p(0)}+\int_{\de\D\setminus\{\tau\}}\Im P(\zeta,s\tau)\,d\mu^\ast(\zeta)\longrightarrow\Im\frac1{p(0)}-\int_{\de\D\setminus\{\tau\}}i\frac{\zeta+\tau}{\zeta-\tau}\,d\mu^\ast(\zeta)=-\beta .
\]
Since $B(s\tau)=\tau(1-s)^2$, we have $\frac{d}{ds}\Im h(s\tau)=\Im\big(\tau h'(s\tau)\big)=\frac{\Im(1/p(s\tau))}{(1-s)^2}$. Hence, by  l'H\^opital's rule,
\[
\lim_{r\to1^-}(1-r)\,\Im h(r\tau)=\lim_{r\to1^-}\frac{\Im h(r\tau)}{(1-r)^{-1}}=\lim_{r\to1^-}\Im\frac1{p(r\tau)}=-\beta .
\]

{\sl Step 3: sufficiency in (1).} Assume $\mu^\ast(\{\tau\})=0$, $\eta(A^-)<+\infty$ and $\beta\leq0$. Then $\beta\in\R$ (see Remark~\ref{Rem:beta-welldef}), and hence $\int_{A^+}\cot\frac\varphi2\,d\mu^\ast(\zeta)<+\infty$, where $\zeta=\tau e^{i\varphi}$ (see \eqref{eq:cot}).

We claim that, for $\zeta=\tau e^{i\varphi}\in A^+\cup\{-\tau\}$, that is, $0<\varphi\leq \pi$,
\begin{equation}\label{eq:elem-A+}
\frac1{|\zeta-\tau|}\leq\frac{\varphi}{|\zeta-\tau|^2}=\frac{\arg(\overline\tau\zeta)}{|\zeta-\tau|^2}\leq\cot\frac\varphi2+\frac\pi2 .
\end{equation}
The first inequality holds because $|\zeta-\tau|=2\sin\frac\varphi2\leq\varphi$. For the second one, note that
\[
\frac{\varphi}{|\zeta-\tau|^2}-\cot\frac\varphi2=\frac{\varphi-2\sin\varphi}{4\sin^2\frac\varphi2},
\]
and, if $\varphi\leq\frac\pi2$ then $\sin\varphi\geq\frac{2\varphi}\pi$, so the numerator is negative, while if $\frac\pi2\leq\varphi\leq \pi$ then the numerator is at most $\pi$ and the denominator is at least $2$.

Recall that, by definition, $\eta=2\pi|\zeta-\tau|^{-2}\mu^\ast$, and by hypothesis $\mu^\ast(\{\tau\})=0$. Now, since $\beta\in \R$ (and by \eqref{eq:cot}) we have
\[
\int_{A^+}\cot\frac\varphi2\,d\mu^\ast<+\infty.
\]
Moreover, $\cot\frac\varphi2=0$ at $\zeta=-\tau$, and $\mu^\ast(\de\D)<+\infty$. On $A^-$,  since $|\zeta-\tau|\leq2$, we have $\frac1{|\zeta-\tau|}\leq\frac2{|\zeta-\tau|^2}$, and $\arg(\overline\tau\zeta)<2\pi$ and $\eta(A^-)<+\infty$ by assumption. On $A^+\cup\{-\tau\}$ we use the inequalities in \eqref{eq:elem-A+}, and on $A^-$ the bound $|\zeta-\tau|^{-1}\leq2|\zeta-\tau|^{-2}$. Putting all together we have
\begin{equation*}
\begin{split}
\int_{\de\D}\frac{d\mu^\ast(\zeta)}{|\zeta-\tau|}&\leq\int_{A^+}\cot\frac\varphi2\,d\mu^\ast+\frac\pi2\,\mu^\ast(\de\D)+2\int_{A^-}\frac{d\mu^\ast(\zeta)}{|\zeta-\tau|^2}
\\&=\int_{A^+}\cot\frac\varphi2\,d\mu^\ast+\frac\pi2\,\mu^\ast(\de\D)+\frac{\eta(A^-)}\pi<+\infty .
\end{split}
\end{equation*}
In particular \eqref{eq:weak-hyp} holds, and Lemma~\ref{lem:h-explicit} applies.

Again using the second inequality in \eqref{eq:elem-A+} on $A^+\cup\{-\tau\}$ and the bound $\arg(\overline\tau\zeta)<2\pi$ on $A^-$  we have
\begin{equation*}
\begin{split}
C_0&:=\frac1{2\pi}\int_{\de\D\setminus\{\tau\}}\arg(\overline\tau\zeta)\,d\eta(\zeta)=\int_{\de\D\setminus\{\tau\}}\frac{\arg(\overline\tau\zeta)}{|\zeta-\tau|^2}\,d\mu^\ast(\zeta)\\&\leq\int_{A^+\cup\{-\tau\}}\Big(\cot\frac\varphi2+\frac\pi2\Big)d\mu^\ast+2\pi\int_{A^-}\frac{d\mu^\ast(\zeta)}{|\zeta-\tau|^2}
\\&\leq\int_{A^+}\cot\frac\varphi2\,d\mu^\ast+\frac\pi2\,\mu^\ast(\de\D)+\eta(A^-)<+\infty .
\end{split}
\end{equation*}

For $\zeta=\tau e^{i\varphi}\in\de\D\setminus\{\tau\}$, that is $\varphi\in(0,2\pi)$, we let
\[
v_\zeta(z):=\frac1\pi\,\Im\log\frac{1-\overline\zeta z}{1-\overline\tau z},\qquad z\in\D,
\]
where $\log$ denotes the principal branch of the logarithm. Since
\[
\log\frac{1-\overline\zeta z}{1-\overline\tau z}=-\frac{i\varphi}{2}+\log\left(e^{i\varphi/2}\frac{1-\overline\zeta z}{1-\overline\tau z}\right)
\]
and $z\mapsto e^{i\varphi/2}\,\frac{1-\overline\zeta z}{1-\overline\tau z}$ is a Moebius transformation which maps $\D$ onto $\{w\in\C: \Im w>0\}$, it follows that $\Im \left(\log e^{i\varphi/2}\frac{1-\overline\zeta z}{1-\overline\tau z}\right)\in (0,\pi)$, thus $\Im \left(\log \frac{1-\overline\zeta z}{1-\overline\tau z}\right)\in (-\frac{\varphi}{2},\pi-\frac{\varphi}{2})$. Hence
\begin{equation}\label{eq:v-zeta}
-\frac{\varphi}{2\pi}<v_\zeta(z)<1-\frac{\varphi}{2\pi},\qquad z\in\D .
\end{equation}

Since $\Re\frac{\overline\tau z}{1-\overline\tau z}=\Re\frac1{1-\overline\tau z}-1>-\frac12$ and $-\beta\geq0$, Lemma~\ref{lem:h-explicit} and \eqref{eq:v-zeta} imply
\[
\Im h(z)=\int_{\de\D\setminus\{\tau\}}v_\zeta(z)\,d\eta(\zeta)-\beta\,\Re\frac{\overline\tau z}{1-\overline\tau z}\geq-\frac1{2\pi}\int_{\de\D\setminus\{\tau\}}\arg(\overline\tau\zeta)\,d\eta(\zeta)+\frac\beta2=-C_0+\frac\beta2 ,
\]
for all $z\in\D$. So $\Im h$ is bounded from below.

{\sl Step 4: necessity in (1).} Assume $\Im h(z)\geq a'$ for all $z\in \D$. By Step~1, $\mu^\ast(\{\tau\})=0$. If $\eta(A^-)=+\infty$, fix $\zeta_1\in A^-$. By Theorem~\ref{thm:heights}, for $\zeta_2\in(\zeta_1,\tau)$ we have 
\[
(\Im h)^\ast(\zeta_2)\leq(\Im h)^\ast(\zeta_1)-\eta((\zeta_1,\zeta_2))\to-\infty
\] as $\zeta_2\to\tau$, a contradiction. Therefore, $\eta(A^-)<+\infty$ and, by Step~2, $-\beta=\lim_{r\to1^-}(1-r)\Im h(r\tau)\geq\lim_{r\to1^-}(1-r)a'=0$.
\end{proof}
\begin{theorem}\label{thm:type}
Let $(\varphi_t)$ be a non-elliptic semigroup in $\D$ with Denjoy-Wolff point $\tau$, spectral value $\lambda$, measure $\mu$, dual measure $\mu^\ast$ and height measure $\eta$. Then
\[
\lambda=2\mu(\{\tau\}).
\]
Moreover:
\begin{enumerate}
\item $(\varphi_t)$ is hyperbolic if and only if $\mu^\ast(\{\tau\})=0$, $\eta_{\rm tot}<+\infty$ and $\beta=0$. In this case $\lambda\,\eta_{\rm tot}=\pi$.
\item $(\varphi_t)$ is parabolic of positive hyperbolic step if and only if $\mu^\ast(\{\tau\})=0$ and one of the following holds:
\begin{enumerate}
\item $\eta(A^+)<+\infty$, $\eta(A^-)<+\infty$ and $\beta\neq0$;
\item $\eta(A^+)<+\infty$, $\eta(A^-)=+\infty$ and $\beta\geq0$;
\item $\eta(A^+)=+\infty$, $\eta(A^-)<+\infty$ and $\beta\leq0$;
\end{enumerate}
\item $(\varphi_t)$ is parabolic of zero hyperbolic step if and only if one of the following holds:
\begin{enumerate}
\item $\mu^\ast(\{\tau\})>0$;
\item $\eta(A^+)=\eta(A^-)=+\infty$;
\item $\eta(A^+)<+\infty$, $\eta(A^-)=+\infty$ and $\beta<0$;
\item $\eta(A^+)=+\infty$, $\eta(A^-)<+\infty$ and $\beta>0$.
\end{enumerate}
\end{enumerate}
\end{theorem}

\begin{proof}
For a function $g$ with $\Re g\geq0$, $(1-r)g(r\tau)\to2\Ma(g)(\{\tau\})$ as $r\to1^-$ \cite[Proposition~2.1.3]{BCDbook}. Since $G(r\tau)=\tau(1-r)^2p(r\tau)$, we get
\begin{equation}\label{Eq:G-p_tau-lambda}
\lim_{r\to 1^-}\frac{G(r\tau)}{\tau(r-1)}=-\lim_{r\to 1^-}(1-r)p(r\tau)=-2\mu(\{\tau\}).
\end{equation}
On the other hand $\angle\lim_{z\to\tau}\frac{G(z)}{z-\tau}=-\lambda$ \cite[Theorem~12.2.5]{BCDbook}. Hence $\lambda=2\mu(\{\tau\})$.

Now, recall that, if $h$ is the Koenigs function of $(\varphi_t)$ then, by \cite[Theorem~9.4.10]{BCDbook}, $(\varphi_t)$ is hyperbolic if and only if $\Im h$ is bounded, parabolic of positive hyperbolic step if and only if $\Im h$ is bounded from below ({\sl respectively} from above) and unbounded from above ({\sl respect.}, from below), and parabolic of zero hyperbolic step if and only if $\Im h$ is unbounded from above and from below. Taking this into account the statement of the theorem follows directly from  Lemma~\ref{lem:below} and we are only left to show that if $(\varphi_t)$ is hyperbolic then $\lambda\,\eta_{\rm tot}=\pi$. 

To this aim,  let $(\varphi_t)$ be hyperbolic, so that $\mu^\ast(\{\tau\})=0$, $\eta_{\rm tot}<+\infty$ and $\beta=0$. Then $\eta_{\rm tot}>0$ for otherwise $\mu^\ast=0$ and $\frac1p\equiv i\Im\frac1{p(0)}=-i\beta=0$, which is impossible. Since $\beta=0$, we have $\frac1{p(r\tau)}=\int\big(P(\zeta,r\tau)-P(\zeta,\tau)\big)\,d\mu^\ast(\zeta)$. Moreover, $|\zeta-r\tau|^2\geq r|\zeta-\tau|^2$ and the dominated convergence theorem gives
\[
\frac1{(1-r)\,p(r\tau)}=-\int_{\de\D}\frac{2\zeta\tau\,d\mu^\ast(\zeta)}{(\zeta-r\tau)(\zeta-\tau)}\longrightarrow-\int_{\de\D}\frac{2\zeta\tau\,d\mu^\ast(\zeta)}{(\zeta-\tau)^2}=2\int_{\de\D}\frac{d\mu^\ast(\zeta)}{|\zeta-\tau|^2}=\frac{\eta_{\rm tot}}\pi .
\]
By \eqref{Eq:G-p_tau-lambda}, $\lambda=\lim_{r\to1^-}(1-r)p(r\tau)=\pi/\eta_{\rm tot}$.
\end{proof}

All the cases of Theorem~\ref{thm:type} occur. In the following examples $\tau=1$, so that $G(z)=(z-1)^2p(z)$ and $h'=\frac{1/p}{(1-z)^2}$, $A^+$ and $A^-$ are the upper and the lower half-circles, and for $\zeta=e^{i\theta}$, $\theta\in(0,2\pi)$,
\[
|\zeta-1|^2=4\sin^2\tfrac\theta2,\qquad i\,\frac{\zeta+1}{\zeta-1}=\cot\tfrac\theta2,\qquad \frac{1-\zeta}{1+\zeta}=-i\tan\tfrac\theta2 .
\]

\begin{example}\label{ex:types}
\begin{enumerate}
\item Let $1/p(z):=\frac{1-z}{1+z}=P(-1,z)$, so that $\mu^\ast=\delta_{-1}$ and $\Im\frac1{p(0)}=0$. Moreover $p(z)=P(1,z)$, so that $\mu=\delta_1$ and $\lambda=2$, and $G(z)=1-z^2$. Hence, $\eta=\frac\pi2\,\delta_{-1}$, $\eta_{\rm tot}=\frac\pi2$ and $\beta=i\frac{-1+1}{-1-1}=0$. The semigroup generated by $G$ is hyperbolic (case (1)), and $\lambda\,\eta_{\rm tot}=\pi$. We have $h(z)=\frac12\log\frac{1+z}{1-z}$, and $\Omega=\{|\Im w|<\frac\pi4\}$ is a strip of width $\frac\pi2=\frac\pi\lambda$ and thus $(\varphi_t)$ is a hyperbolic group. 
\item $1/p(z):=\frac{1-z}{1+z}-i$. As in (1), $\mu^\ast=\delta_{-1}$ and $\eta=\frac\pi2\,\delta_{-1}$, while now $\Im\frac1{p(0)}=-1$, so that $\beta=1$, this is case (2)(a). Here
\[
h(z)=\frac12\log\frac{1+z}{1-z}-i\,\frac z{1-z},
\]
as given by Lemma~\ref{lem:h-explicit}, and $\Im h(z)=\frac12\arg\frac{1+z}{1-z}-\Re\frac1{1-z}+1$ is bounded from above by $\frac\pi4+\frac12$ and unbounded from below.
\item $1/p(z):=\frac{1+z}{1-z}=P(1,z)$, that is, $\mu^\ast=\delta_1$, the case (3)(a). Here $\mu=\delta_{-1}$, so $\lambda=0$, while $\eta=0$ and $\beta=0$. Also, $h(z)=\frac z{(1-z)^2}$ is the Koebe function and $\Omega=\C\setminus(-\infty,-\frac14]$. 
\item $1/p\equiv\pi$, that is, $\mu^\ast=\pi m$ and $G(z)=\frac1\pi(1-z)^2$. Then
\[
d\eta=\frac{2\pi^2}{|\zeta-1|^2}\,dm,
\]
so that $\eta(A^+)=\eta(A^-)=+\infty$, it is case (3)(b) (here $\beta$ is not defined). We have, $h(z)=\frac{\pi z}{1-z}$ and $\Omega=\{\Re w>-\frac\pi2\}$. 
\item For $\gamma\in\R$, let $1/p(z):=e^{i\pi/4}\sqrt{\frac{1-z}{1+z}}-i\gamma$, where $\sqrt{\cdot}$ is the principal branch of the square root. Since $\sqrt{\frac{1-z}{1+z}}$ takes values in the sector $\{|\arg w|<\frac\pi4\}$, we have $\Re\frac1p>0$. For $\zeta=e^{i\theta}$ we have $e^{i\pi/4}\sqrt{-i\tan\frac\theta2}=\sqrt{\tan\frac\theta2}>0$ if $\theta\in(0,\pi)$ and $e^{i\pi/4}\sqrt{-i\tan\frac\theta2}=i\sqrt{|\tan\frac\theta2|}$ if $\theta\in(\pi,2\pi)$. The function $1/p$ extends continuously to $\de\D\setminus\{\pm1\}$, so the singular part of $\mu^\ast$ is carried by $\{\pm1\}$, and it vanishes because $(1-r)\frac1{p(\pm r)}\to0$ \cite[Proposition~2.1.3]{BCDbook}. Hence
\[
d\mu^\ast=\sqrt{\tan\tfrac\theta2}\;\mathbf 1_{(0,\pi)}(\theta)\,dm,\qquad d\eta=\frac{\sqrt{\tan(\theta/2)}}{4\sin^2(\theta/2)}\,\mathbf 1_{(0,\pi)}(\theta)\,d\theta,
\]
and, since the density of $\eta$ behaves like $\theta^{-3/2}/\sqrt2$ as $\theta\to0^+$, $\eta(A^+)=+\infty$ and $\eta(A^-)=0$. Moreover $\Im\frac1{p(0)}=\frac1{\sqrt2}-\gamma$ and, since $\int_0^{\pi/2}\tan^au\,du=\frac{\pi}{2\cos(\pi a/2)}$ for $|a|<1$,
\begin{equation*}
\begin{split}
\int_{\de\D\setminus\{1\}}i\,\frac{\zeta+1}{\zeta-1}\,d\mu^\ast(\zeta)&=\frac1{2\pi}\int_0^\pi\cot\tfrac\theta2\Big(\tan\tfrac\theta2\Big)^{1/2}d\theta\\&=\frac1{2\pi}\int_0^\pi\Big(\tan\tfrac\theta2\Big)^{-1/2}d\theta=\frac1\pi\int_0^{\pi/2}(\tan u)^{-1/2}\,du=\frac1{\sqrt2},
\end{split}
\end{equation*}
so that $\beta=\gamma$. It follows that the semigroup is parabolic of positive hyperbolic step if $\gamma\leq0$ (case (2)(c)) and parabolic of zero hyperbolic step if $\gamma>0$ (case (3)(d)). 
\item For $\gamma\in\R$, let $1/p(z):=e^{-i\pi/4}\sqrt{\frac{1-z}{1+z}}-i\gamma$, which is $\overline{1/p(\overline z)}$ for the function $1/p$ of the previous example with $-\gamma$ in place of $\gamma$. In this case, $d\mu^\ast=\sqrt{|\tan\frac\theta2|}\,\mathbf 1_{(\pi,2\pi)}(\theta)\,dm$, $\eta(A^+)=0$, $\eta(A^-)=+\infty$, $\Im\frac1{p(0)}=-\frac1{\sqrt2}-\gamma$ and $\int_{\de\D\setminus\{1\}}i\frac{\zeta+1}{\zeta-1}\,d\mu^\ast(\zeta)=-\frac1{\sqrt2}$, so that $\beta=\gamma$. Hence, we are in case (2)(b) if $\gamma\geq0$ and case (3)(c) if $\gamma<0$. 
\item $1/p\equiv-i$, that is, $p\equiv i$ and $G(z)=i(z-1)^2$. It follows that $(\varphi_t)$ is a parabolic group (see Remark~\ref{Rem:groups}), $\mu=\mu^\ast=0$, $\eta=0$ and $\beta=-\Im\frac1{p(0)}=1$ and we are in case (2)(a). 
\end{enumerate}
\end{example}

\section{Boundary fixed points, atoms and contact arcs}\label{sec:fixed}

We briefly recall some notions, referring to \cite[Chapters~11--15]{BCDbook} and \cite{BG} for details. Let $(\varphi_t)$ be a semigroup in $\D$, not the trivial group, with infinitesimal generator $G$ and Denjoy-Wolff point $\tau\in\oD$. 
If $(\varphi_t)$ is non-elliptic, its Koenigs function $h$ is the one defined in Section~3. If $(\varphi_t)$ is elliptic, its spectral value $\lambda$ is defined by $\varphi_t'(\tau)=e^{-\lambda t}$, and its Koenigs function is the univalent function $h\colon\mathbb{D}\to\mathbb{C}$ such that $h\circ\varphi_t=e^{-\lambda t}h$ for all $t\ge 0$, normalized so that $h'(\tau)=1$ (see \cite[Chapter 9]{BCDbook}); in particular, $h(\tau)=0$. In both cases we let $\Omega:=h(\mathbb{D})$.
The non-tangential limit $\varphi_t^\ast(\sigma)$ exists at every $\sigma\in\de\D$ \cite[Theorem~11.2.1]{BCDbook}. A point $\sigma\in\de\D$ is a {\sl boundary fixed point} if $\varphi_t^\ast(\sigma)=\sigma$ for all $t\geq0$. We let 
\[
{\rm Fix}(\varphi_t)=\{\sigma\in\partial\D: \varphi_t^\ast(\sigma)=\sigma, \hbox{ for all $t\geq 0$}\}.
\]
Note that, if $(\varphi_t)$ is non-elliptic then its Denjoy-Wolff point belongs to ${\rm Fix}(\varphi_t)$.
If $h$ is the Koenigs function of $(\varphi_t)$, then $h^\ast$ exists (finite or infinite) at every point of $\partial \D$ and by \cite[Proposition~13.6.1]{BCDbook} (for groups this can be checked directly) we have
\begin{equation}\label{Eq:h-fixed-bdm}
{\rm Fix}(\varphi_t)=\{\sigma\in\partial\D: h^\ast(\sigma)=\infty\}.
\end{equation}
Moreover, for every $\sigma\in {\rm Fix}(\varphi_t)$ different from the Denjoy-Wolff point, we actually have $\lim_{z\to \sigma}h(z)=\infty$.

A boundary fixed point $\sigma\neq\tau$ is {\sl regular} if the angular derivative of $\varphi_t$ at $\sigma$ is finite; in this case
\[
\ell_\sigma:=\angle\lim_{z\to\sigma}\frac{G(z)}{z-\sigma}\in(0,+\infty)
\]
exists and $\varphi_t'(\sigma)=e^{\ell_\sigma t}$, so that $\sigma$ is repelling \cite[Theorem~12.2.5]{BCDbook}. The other boundary fixed points $\sigma\neq\tau$ are called {\sl super-repelling}. The {\sl life-time} of $\sigma\in\de\D$ is
\[
T(\sigma):=\sup\{t\geq0:\ \varphi_t^\ast(\sigma)\in\de\D\}\in[0,+\infty],
\]
and $\sigma$ is a {\sl contact point} if $T(\sigma)>0$ \cite[Definitions~14.2.1 and~14.2.3]{BCDbook}. The set $\{t\geq0:\varphi_t^\ast(\sigma)\in\de\D\}$ is an interval containing $0$: if $\varphi_{t_1}^\ast(\sigma)=w\in\D$, then for $t>t_1$, $\varphi_t(r\sigma)=\varphi_{t-t_1}(\varphi_{t_1}(r\sigma))\to\varphi_{t-t_1}(w)\in\D$ as $r\to1^-$. Boundary fixed points are contact points with $T(\sigma)=+\infty$. An open arc $A\subset\de\D$ is a {\sl contact arc} if every point of $A$ is a contact point which is not a boundary fixed point, and it is {\sl maximal} if it is not properly contained in a contact arc \cite[Definition~14.2.4]{BCDbook}. If $\sigma$ is a contact point which is not fixed, then $\{\varphi_t^\ast(\sigma):0<t<T(\sigma)\}$ is a contact arc \cite[Proposition~14.2.2 and Theorem~14.1.1]{BCDbook}. The semigroup moves the points of a contact arc $A$ along $A$, from the {\sl initial point} $x_0(A)$ to the {\sl final point} $x_1(A)$ of $A$: for $x\in A$ and $0\leq t<T(x)$, $\varphi_t^\ast(x)\in A$. 
If $(\varphi_t)$ is not a group, the initial point of a maximal contact arc is either a boundary fixed point or a contact point which is not fixed, and its final point is either $\tau$ or a point of life-time $0$ \cite[Proposition 14.2.6]{BCDbook}.
A maximal arc such that its final point is $\tau\in\partial\D$ is called {\sl exceptional}.  
Finally, if $A$ is a contact arc, then $h$ and $G$ extend holomorphically through $A$, $G$ has no zeros on $A$ and $h$ is injective on $A$. Moreover, if $(\varphi_t)$ is non-elliptic, then $h(A)$ is contained in a horizontal line and
\begin{equation}\label{ eq:h-contact }
h(\varphi_t^*(x))=h(x)+t,\qquad x\in A,\ 0\le t<T(x),
\end{equation}
while, if $(\varphi_t)$ is elliptic, $h(A)$ is contained in a $\lambda$-spiral \cite[Theorems 11.2.3 and 14.2.10]{BCDbook}.


\begin{proposition}\label{prop:BRFP}
Let $(\varphi_t)$ be a semigroup in $\D$, not the trivial group, with Denjoy-Wolff point $\tau$, Berkson-Porta function $p$, measure $\mu$ and dual measure $\mu^\ast$, and let $\sigma\in\de\D\setminus\{\tau\}$. The following are equivalent:
\begin{enumerate}
\item $\sigma$ is a boundary regular fixed point of $(\varphi_t)$;
\item $\int_{\de\D}|\zeta-\sigma|^{-2}d\mu(\zeta)<+\infty$ and
\[
\Im p(0)=\int_{\de\D}i\,\frac{\zeta+\sigma}{\zeta-\sigma}\,d\mu(\zeta);
\]
\item $\mu^\ast(\{\sigma\})>0$.
\end{enumerate}
Moreover, if one (and hence all) of the above conditions holds, then $\mu(\{\sigma\})=0$ and
\[
\ell_\sigma=2|\sigma-\tau|^2\int_{\de\D}\frac{d\mu(\zeta)}{|\zeta-\sigma|^2},\qquad \mu^\ast(\{\sigma\})=\frac{|\sigma-\tau|^2}{2\ell_\sigma}=\left(4\int_{\de\D}\frac{d\mu(\zeta)}{|\zeta-\sigma|^2}\right)^{-1}.
\]
\end{proposition}

\begin{proof}
The equivalence between (1) and (2)  follows from  \cite[Theorem~12.2.5 and Corollary~2.3.6]{BCDbook}, where the regular zeros of a function with non-negative real part are characterized through its Herglotz measure, and the equivalence between (1) and (3) is \cite[Propositions~ 2.1.3 and 15.4.3]{BCDbook}.
\end{proof}

Contact arcs are exactly the $\mu$-null arcs which do not contain boundary fixed points.

\begin{proposition}\label{prop:contact-arc-measure}
Let $(\varphi_t)$ be a semigroup in $\D$, not the trivial group, with infinitesimal generator $G$, Berkson-Porta function $p$, Denjoy-Wolff point $\tau\in\overline{\D}$, measure $\mu$ and dual measure $\mu^\ast$, and let $A\subset\de\D$ be an open arc.
\begin{enumerate}
\item If $A$ is a contact arc, then $\mu(A)=0$.
\item If $\mu(A)=0$, then $G$ extends holomorphically through $A$ and $\Re(\overline\zeta G(\zeta))=0$ for $\zeta\in A$. Moreover, $G$ has at most two zeros in $A$ and every component of $A\setminus\{G=0\}$ is a contact arc. More precisely, 
\begin{itemize}
\item[(a)] if $G$ has exactly one zero $\sigma$ in $A$, then either $\sigma\neq\tau$ and $\sigma$ is a boundary regular (repelling)  fixed point, or $\sigma=\tau$ and $(\varphi_t)$ is parabolic. In this case, $(\varphi_t)$ is of positive hyperbolic step if $\mu^\ast(\{\tau\})=0$ and of zero hyperbolic step if $\mu^\ast(\{\tau\})>0$.
\item[(b)] If $G$ has two zeros  in $A$, then $\{G=0\}\cap A=\{\tau,\sigma\}$ where  $\sigma$ is a boundary regular  (repelling) fixed point and the arc in $A$ joining $\sigma$ and $\tau$ is an exceptional maximal contact arc, $\mu^\ast(\{\tau\})=0$, and $(\varphi_t)$ is a parabolic semigroup of positive hyperbolic step which is not a group.
\end{itemize}
In particular, if $(\varphi_t)$ is hyperbolic or elliptic then $G$ has at most one zero in $A$.
\end{enumerate}
\end{proposition}

\begin{proof}
The statement is trivial if $(\varphi_t)$ is a group (see Remark~\ref{Rem:group-meas}) thus we assume that $(\varphi_t)$ is not a group.

(1) By \cite[Theorem 14.2.10]{BCDbook}, $h$ extends holomorphically through $A$, and thus every $\varphi_t$, $t\ge 0$, extends continuously to $\mathbb{D}\cup A$ (see \cite[Proposition 11.3.1]{BCDbook}).
Moreover, since $A$ is a contact arc, $|\varphi_t^\ast(\sigma)|=|\varphi_t(\sigma)|=1$ for every $\sigma\in A$ and $t\in [0,T(\sigma))$. Let $K\subset A$ be a compact arc and let $\xi_K$ be the end point of $K$ closest to the final point of $A$. For $\zeta\in K$ there is $s\geq 0$ with $\varphi_s^\ast(\zeta)=\xi_K$, and $T(\zeta)=s+T(\xi_K)\geq T(\xi_K)>0$, since $\xi_K\in A$ is a contact point. Hence, $|\varphi_t^\ast|=1$ on $K$ for $0\leq t<T(\xi_K)$ and the measures $-\frac1t\log|\varphi_t^\ast|\,dm$ vanish on $K$ for such $t$. By Corollary~\ref{cor:measure-limit} and the lower semicontinuity of weak-$\ast$ limits on open sets, $(|\zeta-\tau|^2\mu)({\rm int}\,K)=0$. Since $\tau$ is a fixed point, $\tau\notin A$, and exhausting $A$ by compact arcs we get $\mu(A)=0$.

(2) Since $\mu(A)=0$, we have
\[
\Re p(z)=\int_{\de\D}\frac{1-|z|^2}{|\zeta-z|^2}\,d\mu(\zeta)=\int_{\de\D}\mathbf 1_{\partial\D\setminus A}\frac{1-|z|^2}{|\zeta-z|^2}\,d\mu(\zeta).
\]
Therefore, (see, {\sl e.g.}, \cite[Theorem~1.6.2]{BCDbook}), for every $\sigma\in A$ we have $\lim_{z\to \sigma}\Re p(z)=0$. Hence, by \cite[Proposition~2.4.2]{BCDbook}, $p$ extends holomorphically through $A$ and so does $G(z)=B(z)p(z)$. Moreover, $\Re(\overline\zeta G(\zeta))=\Re (\overline\zeta B(\zeta) p(\zeta))\equiv 0$ on $A$, because $\overline\zeta B(\zeta)=-|\zeta-\tau|^2$ by \eqref{eq:BP-boundary}.

Since $(\varphi_t)$ is not the trivial group, the zeros of $G$ on $A$ form a discrete set $\mathcal Z$. Let $\sigma\in \mathcal Z$, $\sigma\neq\tau$. Since $G$ extends holomorphically at $\sigma$, it follows that $G'(\sigma)$ exists finitely and (see \cite[Theorem~12.2.5]{BCDbook}) $\sigma$ is a boundary regular fixed point of $(\varphi_t)$, hence it is repelling.

On each component of $A\setminus \mathcal Z$, $G$ is holomorphic, tangent to $\de\D$ and zero-free, hence the component is a contact arc \cite[Theorem~14.2.10]{BCDbook}.  If $\sigma_1,\sigma_2\in \mathcal Z$ are consecutive, the arc in $A$ between them is a maximal contact arc whose end points are fixed, so its final point is $\tau$ (see \cite[Proposition~14.2.6]{BCDbook}). Hence, if $|\mathcal Z|\geq2$, then $\tau\in \mathcal Z$ and every arc between consecutive points of $\mathcal Z$ has $\tau$ as an end point. This implies that  $|\mathcal Z|\leq3$ and $\tau$ lies between the other points of $\mathcal Z$. In particular, if $(\varphi_t)$ is elliptic, then $|\mathcal Z|\leq1$.

However, if $|\mathcal Z|=3$ and $\mathcal Z=\{\sigma_1,\sigma_2,\tau\}$, then the arcs $A_j\subset A$ between $\sigma_j$ and $\tau$ are  two exceptional maximal contact arcs and by \cite[Corollary~14.2.11]{BCDbook}, $(\varphi_t)$ is hyperbolic. By Theorem~\ref{thm:type}, $\mu(\{\tau\})>0$, a contradiction.

Therefore, $|\mathcal Z|\leq 2$. If $|\mathcal Z|= 2$, then $\tau\in A$, hence by Theorem~\ref{thm:type}, $\mu(\{\tau\})=0$ and $(\varphi_t)$ is parabolic and has an exceptional maximal contact arc, thus, by \cite[Corollary~14.2.11]{BCDbook} it is of positive hyperbolic step, so that $\mu^\ast(\{\tau\})=0$ by Theorem~\ref{thm:type}(3)(a). It cannot be a group because the parabolic group has only one  boundary regular fixed point, its Denjoy-Wolff point.  If $\mathcal Z=\{\sigma\}$ the previous arguments imply that $\sigma$ is either a boundary regular fixed point different from $\tau$ or, if $\sigma=\tau$ then $\mu(\{\tau\})=0$ and hence $(\varphi_t)$ is parabolic.

Finally, if $\mathcal Z=\{\tau\}$ then $(\varphi_t)$ is parabolic and, by Theorem~\ref{thm:type} the atom $\mu^\ast(\{\tau\})$ decides the hyperbolic step.
\end{proof}

\begin{example}\label{ex:two-zeros}
All the cases of Proposition~\ref{prop:contact-arc-measure}(2) occur. Let $\tau=1$. For the hyperbolic group of Example~\ref{ex:types}(1), $\mu=\delta_1$,  $A= \partial\D\setminus\{1\}$, $G(z) = 1-z^2$ has the
only zero $-1$, which is a  boundary regular fixed point. For the parabolic group of Example~\ref{ex:types}(7), $\mu=0$ on $A=\partial\D$ and $G(z)=i(z-1)^2$ has the only zero $1$ and the semigroup is of positive hyperbolic step. For the semigroup of Example~\ref{ex:types}(3), $\mu=\delta_{-1}$, $\mu^\ast=\delta_1$ and $G(z)=\frac{(1-z)^3}{1+z}$. On $A=\de\D\setminus\{-1\}$, $G$ has the only zero $1$ and the semigroup is of zero hyperbolic step. In this case $1$ is the initial point of both maximal contact arcs in $A$, which are mapped by the Koebe function onto the two sides of the slit $(-\infty,-\frac14]$.

We now give an example with two zeros. Let
\[
\Omega=\{w\in\C:\ \Im w>0\}\setminus\{x+\tfrac i2:\ x\leq0\}.
\]
Then $\Omega+t\subset\Omega$ for $t\geq0$ and $\bigcup_{t\geq0}(\Omega-t)$ is the upper half-plane, so $\Omega$ is, up to a translation, the Koenigs domain of a parabolic semigroup of positive hyperbolic step. Let $h:\D\to \Omega$ be the Koenigs function. Since $\partial \Omega$ (in the Riemann sphere) is locally connected, $h$ extends continuously up to the boundary by the Carath\'eodory extension theorem (see, {\sl e.g.}, \cite[Theorem~4.3.1]{BCDbook}). Moreover (see, {\sl e.g.}, \cite[Proposition~4.3.5]{BCDbook}), $h^{-1}(\infty)$ contains two points, say $\sigma, \tau\in\partial\D$, where $\tau$ is the Denjoy-Wolff point of the semigroup and $\sigma$ is a regular repelling boundary fixed point. Also, $h^{-1}(\frac{i}{2})=\{\zeta\}\subset\partial\D$. The open arc $A_1\subset \partial\D$ whose closure joins $\sigma$ and $\tau$ and which does not contain $\zeta$, is mapped by $h$ onto $\R$ and it is an exceptional maximal contact arc (see \cite[Theorem~14.2.10]{BCDbook}). The open arc $A_2\subset \partial\D$ whose closure joins $\sigma$ and $\zeta$ and does not contain $\tau$ is a maximal contact arc starting at $\sigma$ and ending at $\zeta$ and $h(A_2)=\{x+\tfrac i2:\ x<0\}$. Finally, the open arc $A_3\subset \partial\D$ whose closure joins $\zeta$ to $\tau$ and which does not contain $\sigma$ is a maximal contact arc starting at $\tau$ and ending at $\zeta$ and $h(A_3)=\{x+\tfrac i2:\ x<0\}$. Let 
\[
A=A_1\cup A_2\cup A_3\cup \{\tau\}\cup \{\sigma\}=\partial\D\setminus\{\zeta\}.
\]
We claim that $\mu(A)=0$. Indeed, by Proposition~\ref{prop:BRFP} $\mu(\{\sigma\})=0$ and $\mu(A_j)=0$ by Proposition~\ref{prop:contact-arc-measure}. Finally, by Theorem~\ref{thm:type}, $\mu(\{\tau\})=0$ (since $\lambda=0$ because the semigroup is parabolic). Note also that $\mu$ has an atom at $\zeta$, according to the next Corollary~\ref{cor:two-arcs}.
\end{example}

\begin{corollary}\label{cor:two-arcs}
Let $(\varphi_t)$ be a semigroup in $\D$, not the trivial group, with infinitesimal generator $G$, Denjoy-Wolff point $\tau$ and measure $\mu$, and let $A,B$ be two disjoint maximal contact arcs with a common end point $\sigma\neq\tau$. Then $\mu(A\cup B)=0$ and exactly one of the following holds:
\begin{enumerate}
\item $\mu(\{\sigma\})=0$, $G$ extends holomorphically through $A\cup B\cup\{\sigma\}$, $G(\sigma)=0$ and $\sigma$ is a repelling  boundary regular fixed point, which is the initial point of both $A$ and $B$;
\item $\mu(\{\sigma\})>0$, $\sigma$ is a regular pole of $G$, it is not a contact point, and it is the final point of both $A$ and $B$.
\end{enumerate}
In particular, $\sigma\in\partial\D\setminus\{\tau\}$ is the final point of two maximal contact arcs if and only if $\mu(\{\sigma\})>0$ and $\sigma$ is an isolated point of the support of $\mu$.
\end{corollary}

\begin{proof}
We assume that  $(\varphi_t)$ is not a group, since this case is trivial (see Remark~\ref{Rem:group-meas}).

By Proposition~\ref{prop:contact-arc-measure}(1) we have $\mu(A\cup B)=0$.  If $\mu(\{\sigma\})=0$, then the result follows from Proposition~\ref{prop:contact-arc-measure}(2) and  \cite[Proposition~14.2.6]{BCDbook}. 

If $\mu(\{\sigma\})>0$, then $(1-\overline\sigma z)p(z)\to2\mu(\{\sigma\})$ non-tangentially \cite[Proposition~2.1.3]{BCDbook}, hence
\[
\angle\lim_{z\to\sigma}(z-\sigma)G(z)=-\sigma B(\sigma)\,2\mu(\{\sigma\})=2\sigma^2|\sigma-\tau|^2\mu(\{\sigma\})\neq0,
\]
that is, $\sigma$ is a regular pole of $G$. By \cite[Theorem~15.1.7]{BCDbook}, $\varphi_t^\ast(\sigma)\in\D$ for every $t>0$, so $\sigma$ is not a contact point. By \cite[Proposition~14.2.6]{BCDbook}, an initial point which is not a contact point is fixed, hence $\sigma$ is the final point of both arcs.
\end{proof}

\section{Discontinuities and measures}\label{sec:disc}

Let $(\varphi_t)$ be a semigroup in $\D$, not the trivial group, with Denjoy-Wolff point $\tau\in\oD$, Koenigs function $h$ and Koenigs domain $\Omega=h(\D)$ (see Section~\ref{sec:fixed} for the elliptic case). 

For $\sigma\in\de\D$, the {\sl cluster set} of $h$ at $\sigma$,
\[
{\rm Cl}(h,\sigma):=\bigcap_{r>0}\overline{h\big(\D\cap D(\sigma,r)\big)}\subset\C\cup\{\infty\},
\]
is the impression of the prime end of $\Omega$ corresponding to $\sigma$ \cite[Proposition~4.4.4]{BCDbook}, and $h$ has an unrestricted limit at $\sigma$ if and only if ${\rm Cl}(h,\sigma)$ is a single point. We let
\[
S(h):=\{\sigma\in\de\D\setminus\{\tau\}:\ {\rm Cl}(h,\sigma)\ \hbox{contains more than one point}\},
\]
\[
S_u(h):=\{\sigma\in S(h):\ \infty\in{\rm Cl}(h,\sigma)\}.
\]
The points of $S(h)$ are the {\sl discontinuities} of $(\varphi_t)$ and those of $S_u(h)$ are the {\sl unbounded discontinuities}. For non-elliptic semigroups these are the sets introduced in \cite[Section~7]{BGY}.

We also need to recall some facts from \cite[Section~11.3]{BCDbook}. If $h$ has an unrestricted limit at $\sigma\in\de\D$, then every $\varphi_t$ has an unrestricted limit at $\sigma$, locally uniformly in $t$ \cite[Proposition~11.3.1]{BCDbook}. Conversely, for $\sigma\neq\tau$, $\sigma\in S(h)$ if and only if $\varphi_t$ does not extend continuously at $\sigma$ for some---and hence for all---$t>0$ \cite[Proposition~11.3.2]{BCDbook}. On the other hand, every $\varphi_t$ extends continuously at $\tau$ \cite[Corollary~11.3.7]{BCDbook}, while $h$ may have no unrestricted limit at $\tau$ \cite[Example~11.3.3]{BCDbook}. This is the reason why $\tau$ is excluded from $S(h)$. Consequently, all the iterates $\varphi_t$ belong to the disc algebra if and only if one of them does, if and only if $S(h)=\emptyset$ \cite[Theorem~11.3.8]{BCDbook}. The set $S(h)$ can be uncountable \cite[Example~11.3.4]{BCDbook}, it is an $F_\sigma$ set ({\sl i.e.} a countable union of closed sets) because the set of points where the oscillation of $h$ in the spherical metric is at least $1/k$ is closed in $\partial \D$ for every $k$. 
Hence it is Lebesgue measurable, and it is of first category: $h$ has non-tangential limit at every point of $\partial\mathbb{D}$ \cite[Corollary 11.1.7]{BCDbook}, and hence, by Collingwood's maximality theorem (see \cite[Theorem 4.8]{CL}), $h$ has an unrestricted limit at every point of a residual subset of $\partial\mathbb{D}$.

Accumulation points of boundary fixed points which are not fixed are unbounded discontinuities:

\begin{proposition}\label{pro:accumulation}
Let $(\varphi_t)$ be a semigroup in $\D$, not the trivial group, with Denjoy-Wolff point $\tau\in\oD$ and Koenigs function $h$. Let $\sigma\in\de\D\setminus\{\tau\}$ be a point which is not a boundary fixed point of $(\varphi_t)$, and assume that there exists a sequence $\{\sigma_n\}$ of boundary fixed points of $(\varphi_t)$ converging to $\sigma$. Then $\sigma\in S_u(h)$.
\end{proposition}

\begin{proof}
Note that $(\varphi_t)$ is  not a group, since a group has at most two boundary fixed points. We can assume that $\sigma_n\neq \tau$ for all $n$. Since $\sigma_n$ is a repelling boundary fixed point, $\lim_{z\to \sigma_n}h(z)=\infty$ for every $n$, while $h^\ast(\sigma)\in\C$. Choose $z_n\in\D$ with $|z_n-\sigma_n|<1/n$ and $|h(z_n)|>n$. Hence, $z_n\to\sigma$ and $h(z_n)\to\infty$ as $n\to \infty$. Thus ${\rm Cl}(h,\sigma)$ contains both $h^\ast(\sigma)$ and $\infty$, that is, $\sigma\in S_u(h)$.
\end{proof}

\begin{definition} Let $\nu$  be a finite positive Borel measure on $\de\D$. The {\sl logarithmic potential} is given by 
\[
U_\nu(z):=\int_{\de\D}\log\frac1{|\zeta-z|}\,d\nu(\zeta)\in(-\infty,+\infty],\qquad z\in\oD,
\]
while the {\sl  complex logarithmic potential} is
\[
\mathcal L_\nu(z):=-\int_{\de\D}\log(1-\overline\zeta z)\,d\nu(\zeta),\qquad z\in\D,
\]
where $\log$ denotes the principal branch. 
\end{definition}

\begin{lemma}\label{lem:potential}
Let $\nu$ be a finite positive Borel measure on $\de\D$. The logarithmic potential $U_\nu$ is lower semicontinuous on $\oD$, and $\liminf_{z\to \zeta}U_\nu(z)=\lim_{r\to 1^-}U_\nu(r\zeta)= U_\nu(\zeta)$. 
\end{lemma}
\begin{proof}
$U_\nu$ is lower semicontinuous on $\oD$ (see, {\sl e.g.}, \cite[Theorem~3.1.2]{Ra}). In particular, for every $\zeta\in \partial\D$ we have $U_\nu(\zeta)\leq \liminf_{r\to 1^-}U_\nu(r\zeta)$. On the other hand, for $\xi, \zeta\in\partial\D$ we have  $|\xi-r\zeta|^2=r|\xi-\zeta|^2+(1-r)^2$, hence
\begin{equation*}
\begin{split}
U_\nu(r\zeta)&=\frac{1}{2}\int_{\de\D}\log\frac1{|\xi-r\zeta|^2}\,d\nu(\xi)=\frac{1}{2}\int_{\de\D}\log\left(\frac1{r|\xi-\zeta|^2+(1-r)^2}\right)\,d\nu(\xi)\\&\leq \frac{1}{2}\int_{\de\D}\log\left(\frac1{r|\xi-\zeta|^2}\right)\,d\nu(\xi)=
\frac{\nu(\partial\D)}{2}\log\frac{1}{r}+\frac{1}{2}\int_{\de\D}\log\left(\frac1{|\xi-\zeta|^2}\right)\,d\nu(\xi).
\end{split}
\end{equation*}
Therefore $\limsup_{r\to 1^{-}}U_\nu(r\zeta)\leq U_\nu(\zeta)$ and we are done.
\end{proof}

The logarithmic potential associated with $\nu$ is given by  $U_\nu=\Re\mathcal L_\nu$ in $\D$. Since $|\zeta-z|\leq2$, $U_\nu\geq-\nu(\de\D)\log2$ on $\oD$.

The complex potential of the dual measure can be expressed in terms of the Berkson-Porta function:
\begin{lemma}\label{lem:U-mu}
Let $(\varphi_t)$ be a semigroup in $\D$, not the trivial group, with Berkson-Porta function $p$ and dual measure $\mu^\ast$. Then
\[
\mathcal L_{\mu^\ast}(z)=\frac12\int_0^z\left(\frac1{p(w)}-\frac1{p(0)}\right)\frac{dw}{w},\qquad z\in\D.
\]
In particular, $2z\mathcal L_{\mu^\ast}'(z)=\frac1{p(z)}-\frac1{p(0)}$ and
\[
U_{\mu^\ast}(z)=\frac12\,\Re\int_0^z\left(\frac1{p(w)}-\frac1{p(0)}\right)\frac{dw}{w},\qquad z\in\D.
\]
\end{lemma}

\begin{proof}
By the Herglotz representation of $1/p$ and the identity $P(\zeta,z)-1=2z/(\zeta-z)$,
\[
\frac1{p(z)}-\frac1{p(0)}=2z\int_{\de\D}\frac{d\mu^\ast(\zeta)}{\zeta-z}=2z\mathcal L_{\mu^\ast}'(z).
\]
Since $\mathcal L_{\mu^\ast}(0)=0$, the conclusion follows by integration because the integrand has a removable singularity at $0$.
\end{proof}

We recall some elementary properties of logarithmic potentials.

\begin{lemma}\label{lem:potential-boundary}
Let $\nu$ be a finite positive Borel measure on $\de\D$,  let $\sigma\in\de\D$. Write $\mathcal L_\nu=U_\nu+iV_\nu$ in $\D$. Then:
\begin{enumerate}
\item $|V_\nu|\leq\frac\pi2 \nu(\de\D)$ and $|\mathcal L_\nu(z)|\leq C\log\frac{e}{1-|z|}$ for some $C>0$ and all $z\in\D$.
\item If $\nu(\{\sigma\})=0$, then $V_\nu$ has a finite unrestricted limit at $\sigma$. If $\nu(\{\sigma\})>0$, then $U_\nu(z)\to+\infty$ as $\D\ni z\to\sigma$.
\end{enumerate}
\end{lemma}

\begin{proof}
(1) Since $\Re(1-\overline\zeta z)>0$, the arguments of $1-\overline\zeta z$ belong to $(-\pi/2,\pi/2)$. Moreover, $1-|z|\leq|1-\overline\zeta z|\leq2$. The estimates follow.

(2) If $\nu(\{\sigma\})=0$, by the Lebesgue dominated convergence theorem we have
\[
\lim_{z\to\sigma}V_\nu(z)=-\int_{\de\D\setminus\{\sigma\}}\arg(1-\overline\zeta\sigma)\,d\nu(\zeta).
\]
If $\nu(\{\sigma\})>0$, then
\[
U_\nu(z)\geq\nu(\{\sigma\})\log\frac1{|z-\sigma|}-\nu(\de\D)\log2\longrightarrow+\infty.
\]
\end{proof}

We also recall that, by Lemma~\ref{lem:potential}, for every $\sigma\in\de\D$ we have, in $(-\infty,+\infty]$,
\begin{equation}\label{eq:liminf-U}
\liminf_{\D\ni z\to\sigma}U_\nu(z)=\lim_{r\to1^-}U_\nu(r\sigma)=U_\nu(\sigma).
\end{equation}
Indeed, the lower semicontinuity of $U_\nu$ on $\oD$ gives $\liminf_{\D\ni z\to\sigma}U_\nu(z)\geq U_\nu(\sigma)$, while the existence of the radial limit gives the reverse inequality.

The next theorem is the main characterization of discontinuities: they are the points where the potential of $\mu^\ast$ has no limit.

\begin{theorem}\label{thm:potential}
Let $(\varphi_t)$ be a semigroup in $\D$, not the trivial group, with Denjoy-Wolff point $\tau\in\oD$, Koenigs function $h$ and dual measure $\mu^\ast$, and let $\sigma\in\de\D\setminus\{\tau\}$. Then  $h$ has an unrestricted limit at $\sigma$ in $\C\cup\{\infty\}$ if and only if $U_{\mu^\ast}$ has an unrestricted limit at $\sigma$ in $(-\infty,+\infty]$. Moreover, for every sequence $\{z_n\}\subset\D$ converging to $\sigma$, $\lim_{n\to\infty}|h(z_n)|=+\infty$ if and only if $\lim_{n\to\infty}U_{\mu^\ast}(z_n)=+\infty$. In particular, $\lim_{z\to\sigma}h(z)=\infty$ if and only if $\lim_{z\to\sigma}U_{\mu^\ast}(z)=+\infty$. 
Therefore,
\begin{enumerate}
\item $\sigma$ is a boundary fixed point of $(\varphi_t)$ if and only if $U_{\mu^\ast}(\sigma)=+\infty$;
\item the set of discontinuities and the set of unbounded discontinuities of $(\varphi_t)$ are given by
\[
\begin{split}
S(h)&=\{\sigma\in\de\D\setminus\{\tau\}:\ U_{\mu^\ast}(\sigma)<\limsup_{\D\ni z\to\sigma}U_{\mu^\ast}(z)\},\\
S_u(h)&=\{\sigma\in\de\D\setminus\{\tau\}:\ U_{\mu^\ast}(\sigma)<\limsup_{\D\ni z\to\sigma}U_{\mu^\ast}(z)=+\infty\}.
\end{split}
\]
\end{enumerate}
\end{theorem}

\begin{proof}
If $(\varphi_t)$ is a group the result follows easily. Thus we assume $(\varphi_t)$ is not a group. 

Let $U:=U_{\mu^\ast}$ and $\mathcal L:=\mathcal L_{\mu^\ast}=U+iV$. Since $(\varphi_t)$ is not a group we have  $\Re p>0$ in $\D$. Choose $\delta>0$ with $|\sigma-\tau|>\delta$, sufficiently small so that $B$ has no zeros in $D(\sigma,\delta)$, and let $W:=\D\cap D(\sigma,\delta)$. If $\tau\in\D$, let $\lambda:=-G'(\tau)=(1-|\tau|^2)p(\tau)$ be the spectral value of $(\varphi_t)$, so that $\Re\lambda>0$. Since $W$ is simply connected and $h$ does not vanish in $W$, we can choose a holomorphic branch of $\log h$ on $W$. Define the holomorphic function $H\colon W\to\C$ by
\[
H(z):=
\begin{cases}
h(z), & \tau\in\de\D,\\[2mm]
-\dfrac{1}{\lambda}\log h(z), & \tau\in\D.
\end{cases}
\]
In both cases, by Lemma~\ref{lem:U-mu}, for $z\in W$ we have
\[
H'(z)=\frac{1}{G(z)}=\frac1{B(z)p(z)}=\frac1{B(z)p(0)}+A(z)\mathcal L'(z),\qquad A(z):=\frac{2z}{B(z)}.
\]
By \eqref{eq:BP-boundary}, $A$ is holomorphic near $\sigma$ and $A(\sigma)=-2/|\sigma-\tau|^2<0$. Let $E:=H-A\mathcal L$ in $W$. We have
\[
E'(z)=\frac1{B(z)p(0)}-A'(z)\mathcal L(z).
\]
By Lemma~\ref{lem:potential-boundary}(1), shrinking $\delta$ if necessary, $|E'(z)|\leq C\log\frac{e}{1-|z|}$ on $W$. Fix $z_0\in W$. Hence,
\[
E(z)=E(z_0)+(z-z_0)\int_0^1 E'((1-t)z_0+tz)\,dt.
\]
Since $1-|(1-t)z_0+tz|\geq(1-t)(1-|z_0|)$, the integrand is bounded in modulus by the integrable function $C\log\frac{e}{(1-t)(1-|z_0|)}$. For every $t<1$, $(1-t)z_0+t\sigma\in W$, so the Lebesgue dominated convergence theorem shows that $E$ has a finite unrestricted limit at $\sigma$. We have thus obtained the representation
\begin{equation}\label{eq:H-repr}
H(z)=A(z)\mathcal L(z)+E(z),\qquad z\in W,
\end{equation}
where $A$ and $E$ have finite unrestricted limits at $\sigma$ and $A(\sigma)\neq0$. Recall also that $V$ is bounded and $U$ is bounded from below (Lemma~\ref{lem:potential-boundary}(1)). 

\smallskip

{\sl Case 1. $\tau\in\de\D$.} Let $\{z_n\}\subset W$ be a sequence converging to $\sigma$. By \eqref{eq:H-repr}, $|h(z_n)|\to+\infty$ if and only if $|\mathcal L(z_n)|\to+\infty$, and, since $V$ is bounded and $U$ is bounded from below, this happens if and only if $U(z_n)\to+\infty$. Moreover, again by \eqref{eq:H-repr}, $h$ has a finite unrestricted limit at $\sigma$ if and only if $\mathcal L$ does, and, by Lemma~\ref{lem:potential-boundary}(2), this happens if and only if $U$ has a finite unrestricted limit at $\sigma$.

\smallskip

{\sl  Case 2. $\tau\in\D$.} Taking real parts in $\log h=-\lambda A\mathcal L-\lambda E$, we obtain
\[
\log|h(z)|=a(z)U(z)+b(z),\qquad z\in W,
\]
where
\[
a(z):=-\Re(\lambda A(z)),\qquad b(z):=\Im(\lambda A(z))V(z)-\Re(\lambda E(z)).
\]
Since $a(z)\to 2\Re\lambda/|\sigma-\tau|^2>0$ and $b$ is bounded near $\sigma$, it follows that $|h(z_n)|\to+\infty$ if and only if $U(z_n)\to+\infty$. If $U$ has a finite unrestricted limit at $\sigma$, by Lemma~\ref{lem:potential-boundary}(2) so does $\mathcal L$, hence $H$ and $h=\exp(-\lambda H)$ have finite unrestricted limits. Conversely, assume that $h$ has a finite unrestricted limit at $\sigma$. Such a limit is different from $0$, since $h$ is univalent and $h(\tau)=0$. Thus $\log|h|$ has a finite limit and $U$ is bounded near $\sigma$. By Lemma~\ref{lem:potential-boundary}(2), $\mu^\ast(\{\sigma\})=0$, so that $V$, and hence $b$, have finite limits at $\sigma$. Therefore $U=(\log|h|-b)/a$ has a finite unrestricted limit at $\sigma$.

\smallskip 

In both cases we have proved that for every sequence $\{z_n\}$ converging to $\sigma$, $|h(z_n)|\to+\infty$ if and only if $U(z_n)\to+\infty$, and that $h$ has a finite unrestricted limit at $\sigma$ if and only if $U$ does. 

Since the non-tangential limit $h^\ast(\sigma)$ exists in $\C\cup\{\infty\}$, applying the previous equivalence to sequences of the form $\{r_n\sigma\}$ with $r_n\to1^-$, we see that $h^\ast(\sigma)=\infty$ if and only if $\lim_{r\to1^-}U(r\sigma)=+\infty$. Since $(\varphi_t)$ is not a group and $\sigma\neq\tau$, $h^\ast(\sigma)=\infty$ if and only if $\sigma$ is a boundary fixed point, while $\lim_{r\to1^-}U(r\sigma)=U(\sigma)$ by Lemma~\ref{lem:potential}. This proves (1).

Finally, $\sigma\in S(h)$ if and only if $h^\ast(\sigma)\in\C$ and $h$ has no unrestricted limit at $\sigma$, that is, $U$ has no unrestricted limit at $\sigma$ in $(-\infty,+\infty]$. In other words, $\sigma\in S(h)$ if and only if $\liminf_{\D\ni z\to\sigma}U(z)<\limsup_{\D\ni z\to\sigma}U(z)$. By \eqref{eq:liminf-U}, $\liminf_{\D\ni z\to\sigma}U(z)=U(\sigma)$, and the description of $S(h)$ follows. Moreover, $\infty\in{\rm Cl}(h,\sigma)$ if and only if there exists a sequence $\{z_n\}\subset\D$ converging to $\sigma$ such that $|h(z_n)|\to+\infty$, that is, such that $U(z_n)\to+\infty$. Hence $\infty\in{\rm Cl}(h,\sigma)$ if and only if $\limsup_{\D\ni z\to\sigma}U(z)=+\infty$. Since $S_u(h)=\{\sigma\in S(h):\ \infty\in{\rm Cl}(h,\sigma)\}$, the description of $S_u(h)$ follows.
\end{proof}

Combining Proposition~\ref{prop:BRFP} and Theorem~\ref{thm:potential}(1), we have 
\begin{corollary}\label{cor:super-repelling}
Let $(\varphi_t)$ be a semigroup in $\D$, not the trivial group, with Denjoy-Wolff point $\tau\in\oD$  and dual measure $\mu^\ast$. Then
a point $\sigma\in\de\D\setminus\{\tau\}$ is
a super-repelling boundary fixed point if and only if
\[
\mu^\ast(\{\sigma\})=0
\quad\text{and}\quad
U_{\mu^\ast}(\sigma)=+\infty.
\]
\end{corollary}

As recalled before, $S(h)$ is an $F_\sigma$ set of first category in $\de\D$. However, such a set can have full Lebesgue measure:

\begin{proposition}\label{prop:full-measure}
Let $\{x_n\}_{n\geq1}$ be a dense sequence of distinct points in $\de\D\setminus\{1\}$, and let
\[
\mu^\ast:=\sum_{n\geq1}2^{-n}\delta_{x_n},\qquad p(z):=\left(\int_{\de\D}P(\zeta,z)\,d\mu^\ast(\zeta)\right)^{-1},\qquad G(z):=(z-1)^2p(z).
\]
Then $G$ is the infinitesimal generator of a non-elliptic semigroup $(\varphi_t)$ in $\D$ with Denjoy-Wolff point $1$ and dual measure $\mu^\ast$, every $x_n$ is a repelling  boundary regular fixed point, $S(h)=S_u(h)$ and
$m(S(h))=1$.
\end{proposition}

\begin{proof}
Since $\Re p>0$, $G$ is an infinitesimal generator with Denjoy-Wolff point $1$ and dual measure $\mu^\ast$, by \eqref{eq:BP}. By Proposition~\ref{prop:BRFP} each $x_n$ is a boundary regular fixed point. Let ${\rm Fix}(\varphi_t)$ be the set of boundary fixed points of $(\varphi_t)$. Note that $\{x_n\}\cup \{1\}\subseteq {\rm Fix}(\varphi_t)$. Also, for every $x\in{\rm Fix}(\varphi_t)$, we have $h^\ast(x)=\infty$ (see \eqref{Eq:h-fixed-bdm}). Since $h$ is univalent,  it belongs to $H^p$ for $p<\frac{1}{2}$ (see Section~\ref{sec:IO}). Therefore by Fatou's Theorem, $m({\rm Fix}(\varphi_t))=0$. 

Now, $\{x_n\}$ is dense in $\partial\D$. Therefore every $\sigma\in\de\D\setminus {\rm Fix}(\varphi_t)$  is an accumulation point of boundary fixed points. Hence,  $\sigma\in S_u(h)$ by Proposition~\ref{pro:accumulation}. 
Therefore, $\partial\mathbb{D}=\mathrm{Fix}(\varphi_t)\cup S_u(h)$. Since $1\notin S(h)$ by definition and $h$ has unrestricted limit $\infty$ at every boundary fixed point different from $1$ (see Section~5), we have $\mathrm{Fix}(\varphi_t)\cap S(h)=\emptyset$. Hence $S(h)=S_u(h)=\partial\mathbb{D}\setminus\mathrm{Fix}(\varphi_t)$, and $m(S(h))=1$ because $m(\mathrm{Fix}(\varphi_t))=0$.
\end{proof}

\section{The set of boundary fixed points}\label{sec:fixed-set}

Theorem~\ref{thm:potential}(1) allows us to characterize the subsets of $\de\D$ which are the set of boundary fixed points of a semigroup. Recall that, for a semigroup $(\varphi_t)$ in $\D$ we denote by ${\rm Fix}(\varphi_t)$ the set of its boundary fixed points. 

For a finite positive Borel measure $\nu$ on $\de\D$, the integral defining the logarithmic potential $U_\nu$ in Section~\ref{sec:disc} makes sense for every $z\in\C$, and in this section we consider $U_\nu$ as a function on $\C$ with values in $(-\infty,+\infty]$. Strictly speaking, $U_\nu$ is the logarithmic potential (in the sense of \cite[Definition~3.1.1]{Ra}) of the compactly supported measure on $\C$ which assigns to each Borel set $X\subset\C$ the value $\nu(X\cap\de\D)$. Clearly, $U_\nu(z)\in\R$ for all $z\in\C\setminus\de\D$.

Recall that a set $E\subset\C$ is a {\sl $G_\delta$ set} if it is a countable intersection of open subsets of $\C$. We refer to \cite[Chapter~5]{Ra} for the notion of logarithmic capacity. Recall  that if $f$ is a univalent function on $\D$ then the set of points $\Lambda_\infty(f):=\{\sigma\in\partial\D: f^\ast(\sigma)=\infty\}$ has  logarithmic capacity zero (see, {\sl e.g.}, \cite[Theorem~9.19]{Pom}) and it is therefore contained in a $G_\delta$ set of logarithmic capacity zero. We do not know whether $\Lambda_\infty(f)$ is always a $G_\delta$ set (the question of describing the sets $\Lambda_\infty(f)$ is raised in \cite{TS}). However, the set
\[
\Lambda^u_\infty(f):=\{\sigma\in\de\D:\ \lim_{\D\ni z\to\sigma}f(z)=\infty\}\subseteq\Lambda_\infty(f)
\]
of points where $f$ has {\sl unrestricted} limit $\infty$ is easily seen to be a $G_\delta$ set. Indeed, let 
\[
L_f(\sigma):=\liminf_{\D\ni z\to\sigma}|f(z)|\in[0,+\infty],
\]
 for $\sigma\in\de\D$. The function $L_f$ is the lower semicontinuous extension of $|f|$ on $\de\D$. Therefore $\{\sigma\in\de\D: L_f(\sigma)>n\}$ is open for every $n\in\N$, and $\Lambda^u_\infty(f)=\bigcap_{n}\{\sigma\in\de\D: L_f(\sigma)>n\}$ is a $G_\delta$ set.

Let $(\varphi_t)$ be a semigroup in $\D$, not the trivial group, with Denjoy-Wolff point $\tau\in\oD$ and Koenigs function $h$. By \eqref{Eq:h-fixed-bdm}, ${\rm Fix}(\varphi_t)=\Lambda_\infty(h)$ has logarithmic capacity zero. Moreover, $h$ has unrestricted limit $\infty$ at every point of ${\rm Fix}(\varphi_t)\setminus\{\tau\}$ (see Section~\ref{sec:fixed}), so that
\[
{\rm Fix}(\varphi_t)=\big(\Lambda^u_\infty(h)\cap(\de\D\setminus\{\tau\})\big)\cup\big(\{\tau\}\cap\de\D\big).
\]
Since $\de\D\setminus\{\tau\}$ is open and $\{\tau\}$ is closed, it follows that ${\rm Fix}(\varphi_t)$ is a $G_\delta$ set of logarithmic capacity zero. The content of the following result is the converse: every $G_\delta$ set of logarithmic capacity zero is the set of boundary fixed points of a semigroup, which can be chosen of any prescribed type.

We remark that a related  result for univalent functions is due to Danielyan and Totik \cite{DT}: every $G_\delta$ subset of $\de\D$ of logarithmic capacity zero is the set where the radial limits of a suitable univalent function vanish (see also \cite{Ko} for the set where the radial limits of a bounded univalent function do not exist). 

\begin{theorem}\label{thm:fixed-capacity}
Let $(\varphi_t)$ be a semigroup in $\D$, not the trivial group. Then ${\rm Fix}(\varphi_t)$ is a $G_\delta$ set of logarithmic capacity zero. Conversely, if $F\subset\de\D$ is a $G_\delta$ set of logarithmic capacity zero then:\begin{enumerate}
\item for every  $\tau\in\D$, there is an elliptic semigroup with Denjoy-Wolff point $\tau$ such that ${\rm Fix}(\varphi_t)=F$,
\item for every $\tau\in\partial \D$ and $\lambda>0$ there is a hyperbolic semigroup with Denjoy-Wolff point $\tau$, spectral value $\lambda$ and ${\rm Fix}(\varphi_t)=F\cup\{\tau\}$,
\item for every $\tau\in\partial \D$ there is a parabolic semigroup of positive hyperbolic step with Denjoy-Wolff point $\tau$ and ${\rm Fix}(\varphi_t)=F\cup\{\tau\}$,
\item for every $\tau\in\partial \D$ there is a parabolic semigroup of zero hyperbolic step with Denjoy-Wolff point $\tau$ and ${\rm Fix}(\varphi_t)=F\cup\{\tau\}$.
\end{enumerate}
\end{theorem}

\begin{proof}
The first part of the statement has been proved above. Conversely, let $F$ be a $G_\delta$ set of logarithmic capacity zero. We first show that every non-empty $G_\delta$ subset of $\de\D$ of logarithmic capacity zero is the set where the logarithmic potential of a suitable measure is infinite. More precisely, we claim that, if $K\subset\de\D$ is a non-empty $G_\delta$ set of logarithmic capacity zero, then there exists a finite positive Borel measure $\2\nu\neq0$ on $\de\D$ such that
\begin{equation}\label{eq:K-infinity}
K=\{\sigma\in\de\D:\ U_{\2\nu}(\sigma)=+\infty\}.
\end{equation}
In order to prove the claim, let $g$ be the Green function of the disc $D(0,2)$, that is,
\[
g(z,w):=\log\left|\frac{4-\overline{w}z}{2(z-w)}\right|,\qquad z,w\in D(0,2),
\]
which satisfies the hypotheses of \cite[pp.~108--109]{Ch} (see also \cite[Notes to Chapter~1.V, Section~2]{Do}); in particular, the maximum and the domination principles required there follow from \cite[Theorem~5.1.11]{AG}. For a finite positive Borel measure $\nu$ on $\de\D$ let
\[
g\nu(z):=\int_{\de\D}g(z,w)\,d\nu(w),\qquad z\in D(0,2).
\]
Since $2<|4-\overline{w}z|<6$ for $z\in D(0,2)$ and $w\in\de\D$, we have
\begin{equation}\label{eq:Green-log}
0\leq g\nu(z)-U_\nu(z)=\int_{\de\D}\log\frac{|4-\overline{w}z|}{2}\,d\nu(w)\leq\nu(\de\D)\log3,\qquad z\in D(0,2).
\end{equation}
In particular, $g\nu$ and $U_\nu$ take the value $+\infty$ at exactly the same points of $D(0,2)$.

Since $K$ is a bounded $G_\delta$ set of logarithmic capacity zero, it is a polar set in the sense of \cite[Definition~5.1.1]{AG} (see \cite[Corollary~5.8.7]{AG}), and hence it has outer Green capacity zero with respect to $D(0,2)$ (see \cite[Corollary~5.5.7]{AG}). Therefore, by \cite[Th\'eor\`eme, p.~108]{Ch}, there exists a finite positive Borel measure $\nu$ on $D(0,2)$, concentrated on $K$, such that
\[
K=\Big\{z\in D(0,2):\ \int_{D(0,2)}g(z,w)\,d\nu(w)=+\infty\Big\}.
\]
Let $\2\nu$ be the restriction of $\nu$ to the Borel subsets of $\de\D$. Since $\nu$ is concentrated on $K\subset\de\D$, we have $\int_{D(0,2)}g(z,w)\,d\nu(w)=g\2\nu(z)$ for all $z\in D(0,2)$. Moreover, $\2\nu\neq0$, for otherwise the previous set would be empty. Hence, by \eqref{eq:Green-log}, $K=\{z\in D(0,2):\ U_{\2\nu}(z)=+\infty\}$, and, since $K\subset\de\D$, \eqref{eq:K-infinity} follows.

\smallskip

{\sl  (1).} Let $\tau\in\D$. If $F=\emptyset$, let $R_\tau(z):=\frac{z-\tau}{1-\overline{\tau}z}$. Then $\varphi_t(z):=R_\tau^{-1}\big(e^{-t}R_\tau(z)\big)$ is an elliptic semigroup, not the trivial group, with Denjoy-Wolff point $\tau$ and without boundary fixed points, since $|R_\tau(\varphi^\ast_t(\sigma))|=e^{-t}<1$ for all $\sigma\in\de\D$ and $t>0$.

Assume now that $F\neq\emptyset$, and let $\2\nu\neq0$ be the measure satisfying \eqref{eq:K-infinity} with $K:=F$. Let
\[
q(z):=\int_{\de\D}\frac{\zeta+z}{\zeta-z}\,d\2\nu(\zeta),\qquad z\in\D.
\]
Since $\2\nu\neq0$, we have $\Re q>0$ in $\D$. Let
\[
G(z):=(\overline{\tau}z-1)(z-\tau)\,\frac{1}{q(z)},\qquad z\in\D.
\]
By the Berkson-Porta formula \eqref{eq:BP}, $G$ is the infinitesimal generator of an elliptic semigroup $(\varphi_t)$ in $\D$, not the trivial group, with Denjoy-Wolff point $\tau$ and Berkson-Porta function $1/q$. Moreover, its dual measure is $\Ma(q)=\2\nu$. Hence, by Theorem~\ref{thm:potential}(1) and \eqref{eq:K-infinity},
\[
{\rm Fix}(\varphi_t)=\{\sigma\in\de\D:\ U_{\2\nu}(\sigma)=+\infty\}=F,
\]
and (1) is proved.

\smallskip

{\sl (2), (3) and (4).} Fix $\tau\in\de\D$ and let $K:=F\cup\{\tau\}$ (note that, if $\tau\in F$ then $K=F$). Then $K$ is a non-empty $G_\delta$ set of logarithmic capacity zero, because, in case $\tau\not\in F$, $\{\tau\}$ is a $G_\delta$ set of logarithmic capacity zero and the union of two such sets is again a $G_\delta$ set of logarithmic capacity zero (see \cite[Corollaries~5.1.4 and~5.8.7]{AG}). Let $\2\nu\neq0$ be the measure satisfying \eqref{eq:K-infinity}, and let $\mu_\tau$ be the finite positive Borel measure on $\de\D$ defined by
\[
d\mu_\tau(\zeta):=|\zeta-\tau|^2\,d(\2\nu+m)(\zeta).
\]
 The measure $\mu_\tau$ has the following properties:
\begin{enumerate}
\item[(a)] $\mu_\tau\neq0$, $\mu_\tau(\{\tau\})=0$ and
\[
M:=\int_{\de\D\setminus\{\tau\}}\frac{d\mu_\tau(\zeta)}{|\zeta-\tau|^2}=\2\nu(\de\D\setminus\{\tau\})+1\in[1,+\infty);
\]
\item[(b)] $\{\sigma\in\de\D\setminus\{\tau\}:\ U_{\mu_\tau}(\sigma)=+\infty\}=F\setminus\{\tau\}$.
\end{enumerate}
Property (a) is clear, since $m$ is the normalized Lebesgue measure. As for (b), fix $\sigma\in\de\D\setminus\{\tau\}$, let $\delta:=\min\{1,|\sigma-\tau|/2\}$ and $I:=\de\D\cap D(\sigma,\delta)$. For $\zeta\in I$ we have $|\zeta-\tau|\geq|\sigma-\tau|-|\zeta-\sigma|\geq\delta$ and $\log\frac{1}{|\zeta-\sigma|}>0$, hence
\[
\delta^2\int_I\log\frac{1}{|\zeta-\sigma|}\,d\2\nu(\zeta)\leq\int_I\log\frac{1}{|\zeta-\sigma|}\,|\zeta-\tau|^2\,d\2\nu(\zeta)\leq4\int_I\log\frac{1}{|\zeta-\sigma|}\,d\2\nu(\zeta).
\]
On the other hand, the function $\zeta\mapsto\log\frac{1}{|\zeta-\sigma|}$ is bounded on $\de\D\setminus I$, so that its integrals on $\de\D\setminus I$ with respect to the finite measures $\2\nu$ and $|\zeta-\tau|^2\2\nu$ are finite. Therefore, $U_{|\zeta-\tau|^2\2\nu}(\sigma)=+\infty$ if and only if $U_{\2\nu}(\sigma)=+\infty$, that is, by \eqref{eq:K-infinity} and since $\sigma\neq\tau$, if and only if $\sigma\in F$. Moreover, $U_{|\zeta-\tau|^2m}(\sigma)\in\R$, because $|\zeta-\tau|^2\leq4$ and $\zeta\mapsto\log|\zeta-\sigma|$ belongs to $L^1(m)$. Since $U_{\mu_\tau}=U_{|\zeta-\tau|^2\2\nu}+U_{|\zeta-\tau|^2m}$ on $\de\D$ (both terms are bounded from below, since $\log\frac{1}{|\zeta-\sigma|}\geq-\log2$ for $\zeta\in\de\D$), (b) follows.

Now, given a finite positive Borel measure $\rho\neq0$ on $\de\D$ and $c\in\R$, let
\[
p(z):=\left(ic+\int_{\de\D}\frac{\zeta+z}{\zeta-z}\,d\rho(\zeta)\right)^{-1},\qquad G(z):=(\overline\tau z-1)(z-\tau)\,p(z),\qquad z\in\D.
\]
Since $\rho\neq0$, the function $\frac{1}{p}$ has positive real part in $\D$, hence $p$ is holomorphic in $\D$ and $\Re p>0$. By the Berkson-Porta formula \eqref{eq:BP}, $G$ is the infinitesimal generator of a non-elliptic semigroup $(\varphi_t)$ in $\D$, not the trivial group, with Denjoy-Wolff point $\tau$, Berkson-Porta function $p$, dual measure $\mu^\ast=\Ma(1/p)=\rho$ and $\Im\frac{1}{p(0)}=c$.

We first show that, if $\rho=k\mu_\tau+s\delta_\tau$ for some $k>0$ and $s\geq0$, then
\begin{equation}\label{eq:Fix-A-tau}
{\rm Fix}(\varphi_t)=F\cup\{\tau\}.
\end{equation}
Indeed, for $\sigma\in\de\D\setminus\{\tau\}$ we have $U_\rho(\sigma)=k\,U_{\mu_\tau}(\sigma)+s\log\frac{1}{|\sigma-\tau|}$, and the last term is finite. Hence, by Theorem~\ref{thm:potential}(1) and (b),
\[
{\rm Fix}(\varphi_t)\setminus\{\tau\}=\{\sigma\in\de\D\setminus\{\tau\}:\ U_{\mu_\tau}(\sigma)=+\infty\}=F\setminus\{\tau\}.
\]
Since the Denjoy-Wolff point $\tau$ of the non-elliptic semigroup $(\varphi_t)$ belongs to ${\rm Fix}(\varphi_t)$, \eqref{eq:Fix-A-tau} follows.

Next, assume that $\rho=k\mu_\tau$ for some $k>0$. Then $\mu^\ast(\{\tau\})=k\mu_\tau(\{\tau\})=0$ by (a), and the height measure of $(\varphi_t)$ is $\eta=\frac{2\pi}{|\zeta-\tau|^2}\,k\mu_\tau=2\pi k(\2\nu+m)$ on $\de\D\setminus\{\tau\}$, so that, by (a),
\[
\eta_{\rm tot}=2\pi kM\in(0,+\infty).
\]
In particular, $\eta(A^+)<+\infty$ and $\eta(A^-)<+\infty$, and the number $\beta$ of Definition~\ref{def:beta} is well defined and real (see Remark~\ref{Rem:beta-welldef}). Since $\big|i\frac{\zeta+\tau}{\zeta-\tau}\big|\leq\frac{4}{|\zeta-\tau|^2}$ for $\zeta\in\de\D\setminus\{\tau\}$, by (a) the number
\[
I_\tau:=\int_{\de\D\setminus\{\tau\}}i\,\frac{\zeta+\tau}{\zeta-\tau}\,d\mu_\tau(\zeta)
\]
is real, and, by definition,
\[
\beta=k\,I_\tau-c.
\]

(2) Let $\lambda>0$, and take $k:=\frac{1}{2\lambda M}$, $\rho:=k\mu_\tau$ and $c:=kI_\tau$. Then $\mu^\ast(\{\tau\})=0$, $\eta_{\rm tot}<+\infty$ and $\beta=0$. Hence, by Theorem~\ref{thm:type}(1), $(\varphi_t)$ is hyperbolic and its spectral value is
\[
\frac{\pi}{\eta_{\rm tot}}=\frac{\pi}{2\pi kM}=\lambda.
\]
By \eqref{eq:Fix-A-tau}, ${\rm Fix}(\varphi_t)=F\cup\{\tau\}$, and (2) follows.

(3) Take $\rho:=\mu_\tau$ and $c:=I_\tau-1$. Then $\mu^\ast(\{\tau\})=0$, $\eta(A^+)<+\infty$, $\eta(A^-)<+\infty$ and $\beta=1\neq0$. Hence, by Theorem~\ref{thm:type}(2)(a), $(\varphi_t)$ is parabolic of positive hyperbolic step, and ${\rm Fix}(\varphi_t)=F\cup\{\tau\}$ by \eqref{eq:Fix-A-tau}.

(4) Take $\rho:=\mu_\tau+\delta_\tau$ and $c:=0$. Then $\mu^\ast(\{\tau\})=1>0$, and, by Theorem~\ref{thm:type}(3)(a), $(\varphi_t)$ is parabolic of zero hyperbolic step. Again, ${\rm Fix}(\varphi_t)=F\cup\{\tau\}$ by \eqref{eq:Fix-A-tau}.
\end{proof}

Since Borel sets of logarithmic capacity zero have zero Lebesgue measure, Theorem~\ref{thm:fixed-capacity} implies in particular that $m({\rm Fix}(\varphi_t))=0$ for every semigroup $(\varphi_t)$ in $\D$, other than the trivial group. This is in stark contrast with the set of discontinuities, which, by Proposition~\ref{prop:full-measure}, can have full Lebesgue measure.

\section{Statement regarding the use of AI}

The foundational material for this paper was developed by the authors over the preceding three years. Opus 5.5 Claude (Anthropic) was employed to consolidate handwritten notes into an initial draft. Furthermore, the proof of Theorem~\ref{thm:type} was developed through iterative dialogue with Opus 5.5 Claude (Anthropic), building upon the authors' mathematical concepts and insights. Opus 5.5 Claude (Anthropic) also assisted in drafting the manuscript and suggesting bibliography. The authors subsequently verified and refined the proofs, and they assume full responsibility for the content of the final manuscript.

\end{document}